\documentclass[final,notitlepage,12pt,reqno,tbtags]{amsart}
\usepackage{graphicx,slashed}
\usepackage{calc}
\usepackage{url}
\usepackage{mathrsfs}
\newlength{\depthofsumsign}
\makeatletter
\let\I\@undefined
\makeatother
\usepackage{geometry}
\usepackage{indentfirst}
\usepackage[normalem]{ulem}
\usepackage{float}
\usepackage{amsmath,amsthm}

\usepackage{enumitem}[2011/09/28]
\setenumerate{align=left, leftmargin=0pt,labelsep=.5em, labelindent=0\parindent,listparindent=\parindent,itemindent=*}
\usepackage{array}
\usepackage{empheq}

\usepackage{caption}[2012/02/19]

\usepackage{longtable,lscape}

\usepackage{amssymb,bm,amsfonts,colonequals}

\usepackage[OT2,T1,T2A]{fontenc}

\usepackage[english,french,german,russian]{babel}

\DeclareMathOperator{\IKM}{\mathbf{IKM}}
\DeclareMathOperator{\IvKM}{\mathbf{\widetilde IKM}}

\DeclareMathOperator{\IKvM}{\mathbf{I\widetilde KM}}

\DeclareMathOperator{\gl}{\kern-.1em\varGamma\kern-.75em\mathit{L}\kern.1em}

\DeclareMathOperator{\D}{d}
\DeclareMathOperator{\I}{Im}
\DeclareMathOperator{\R}{Re}

\DeclareMathOperator{\Kl}{Kl}
\DeclareMathOperator{\Sym}{Sym}

\usepackage{Baskervaldx}
\usepackage[baskervaldx]{newtxmath}

\usepackage[scr=rsfs]{mathalfa}
\DeclareMathAlphabet{\mathsf}{OT1}{\sfdefault}{m}{n}
\SetMathAlphabet{\mathsf}{bold}{OT1}{\sfdefault}{m}{n}
\DeclareSymbolFontAlphabet{\mathbb}{AMSb}

\usepackage{appendix,extarrows}

\def\eor{\hfill$ \square$}

\def\RotSymbol#1#2#3{\rotatebox[origin=c]{#1}{$#2#3$}}

\def\SunRise{\mathpalette{\RotSymbol{-48}}\varnothing}
\theoremstyle{plain}
\newtheorem{theorem}{Theorem}[section]
\newtheorem{proposition}[theorem]{Proposition}
\newtheorem{lemma}[theorem]{Lemma}
\newtheorem{corollary}[theorem]{Corollary}

\newtheorem{conjecture}[theorem]{Conjecture}

\newenvironment{remark}[1][Remark]{\begin{trivlist}
\item[\hskip \labelsep {\bfseries #1}]}{\end{trivlist}}

\newbox\shell
\newcommand{\dia}[2]{\setbox\shell=\hbox{\begin{picture}(180,120)(-90,-60)#1
\put(-90,-60){\makebox(180,120)[b]{\large #2}}\end{picture}}\dimen0=\ht
\shell\multiply\dimen0by7\divide\dimen0by16\raise-\dimen0\box\shell\hfill}

\newcommand{\vtx}{\circle*{10}}

\theoremstyle{definition}
\newtheorem{definition}[theorem]{Definition}

\numberwithin{equation}{section}

\usepackage{microtype}
\usepackage{tikz}

\tikzset{>=stealth}

\usepackage{color}

\usepackage{trimclip}
\makeatletter
\DeclareRobustCommand{\leftloop}{%
  \mathrel{\mathpalette\left@loop\relax}%
}
\newcommand{\left@loop}[2]{%
  \smash{\clipbox{0 {-.1\height} {.27\width} {-.1\height}}{$\m@th#1{\looparrowright}$}}%
  \mkern-1mu
}
\DeclareRobustCommand{\leftlooq}{%
  \mathrel{\mathpalette\left@looq\relax}%
}

\newcommand{\left@looq}[2]{%
  \smash{\clipbox{{.27\width} {-.1\height} 0 {-.1\height}}{$\m@th#1{\mathpalette{\RotSymbol{-180}}\looparrowright}$}}%
  \mkern-1mu
}
\DeclareRobustCommand{\rightloop}{%
  \mathrel{\mathpalette\right@loop\relax}%
}
\newcommand{\right@loop}[2]{%
  \smash{\clipbox{{.27\width} {-.1\height} 0 {-.1\height}}{$\m@th#1{\looparrowleft}$}}%
  \mkern-1mu
}

\makeatother

\begin{document}

\pagenumbering{roman}
\selectlanguage{english}
\title{Mahler measures and vacuum determinants}
\author{Yajun Zhou}
\address{Program in Applied and Computational Mathematics (PACM), Princeton University, Princeton, NJ 08544} \email{yajunz@math.princeton.edu}\curraddr{\textrm{} \textsc{Academy of Advanced Interdisciplinary Studies (AAIS), Peking University, Beijing 100871, P. R. China}}\email{yajun.zhou.1982@pku.edu.cn}
\thanks{\indent * This research was supported in part  by the Applied Mathematics Program within the Department of Energy
(DOE) Office of Advanced Scientific Computing Research (ASCR) as part of the Collaboratory on
Mathematics for Mesoscopic Modeling of Materials (CM4)}
\date{\today}


\begin{abstract}
   For each $ n\in\mathbb Z_{\geq4}$, we show that the logarithmic Mahler measure $ m(1+x_1+\dots+x_n)$ in the \mbox{Rodr\'iguez}-\mbox{Villegas} family is representable through a corresponding vacuum determinant of  Broadhurst--Mellit type. In the case of $n=4$, we give alternative integral and series representations of the logarithmic Mahler measure, based on a recently verified conjecture of \mbox{Rodr\'iguez}-\mbox{Villegas.}  \end{abstract}
\maketitle

\pagenumbering{roman}



\pagenumbering{arabic}
\section{Introduction}
\subsection{Mahler measures and Rodr\'iguez-Villegas conjectures}The \textit{logarithmic Mahler measure} $m(P)$ \big[being the logarithm of the \textit{Mahler measure} $ M(P)=e^{m(P)}$\big] of a non-zero Laurent polynomial $ P\in\mathbb C[z_1^{\pm1},\dots, z_n^{\pm1}]\smallsetminus\{O\}$ is defined by an integral over the $n$-torus $ \mathbb T^n$:
\begin{align}\begin{split}
m(P)\colonequals {}&\frac{1}{(2\pi i)^n}\int_{\mathbb T^n}\frac{\D z_1}{z_1}\cdots \frac{\D z_n}{z_n}\log|P(z_1,\dots,z_n)|\\={}&\int_0^1\D t_1\cdots\int_0^1\D t_n\,\log\big|P\big(e^{2\pi i t_1},\dots,e^{2\pi i t_n}\big)\big|.\end{split}\label{eq:mP_defn}
\end{align} In 2003, Fernando Rodr\'iguez-\mbox{Villegas}  reported empirical evidence for two remarkable formulae  \cite[\S8]{BoydLindRVDeninger2003} that associate logarithmic Mahler measures of multivariate polynomials with special  $L$-values attached to cusp forms $f_{k,N} $ of weights $k\in\{3,4\}$ and levels $ N\in\{15,6\}$.

 \begin{conjecture}[Rodr\'iguez-\mbox{Villegas}]\label{conj:RV}The following formulae are true:\footnote{Brunault--Wang \cite{BrunaultWang2026m5,BrunaultWang2026m4m7} constructed AI-assisted proofs for both \eqref{eq:m_RV5} and \eqref{eq:m_RV6}, with LEAN\ formalizations.}\begin{align}\mathsf{m}_3\colonequals
m\left( 1+\sum^4_{j=1}x_j \right)={}&6\left( \frac{\sqrt{15}}{2\pi} \right)^{5}L(f_{3,15},4),\label{eq:m_RV5}
\\\mathsf{m}_4\colonequals m\left( 1+\sum^5_{j=1}x_j \right)={}&\frac{648}{ \pi^{6}}L(f_{4,6},5),\label{eq:m_RV6}\end{align}where the  special  $L$-values\begin{align}
L(f,s)\colonequals \frac{1}{\Gamma(s)}\int_0^{\infty} f(iy)(2\pi y)^{s}\frac{\D y}{y}.
\end{align}are normalized by Euler's gamma function   $ \Gamma(s)=\sum^\infty_{n=0}\frac{(-1)^n}{n!(n+s)}+\int_1^\infty e^{-t}t^{s-1}\D t,s\in\mathbb C\smallsetminus\mathbb Z_{\leq0}$ \cite[p.~163, (3)]{SteinII}, and the cusp forms\begin{align}
f_{3,15}(\tau)\colonequals{}&[\eta(3\tau)\eta(5\tau)]^3+[\eta(\tau)\eta(15\tau)]^3,\\f_{4,6}(\tau)\colonequals{}&[\eta(\tau)\eta(2\tau)\eta(3\tau)\eta(6\tau)]^{2}
\end{align}are definable through the Dedekind eta function  $ \eta(\tau)\colonequals e^{\pi i\tau/12}\prod_{n=1}^\infty(1-e^{2\pi in\tau})$ for $ \I\tau>0$.

\end{conjecture}

The choices of the cusp forms $ f_{3,15}$ and $ f_{4,6}$ in the aforementioned conjectures have deep roots in the \'etale cohomologies of the smooth Calabi--Yau models $ \mathcal Y_n$ for the varieties $\mathcal V_n$, which are the minimal resolutions of singularities for the complete intersections \begin{align}
\left\{[u_1:\cdots:u_{n}]\in\mathbb C\mathbb P^{n-1}\left|\sum_{j=1}^n u_j=\sum^n_{j=1}\frac{1}{u_j}=0\right.\right\},\label{eq:Vn_defn}
\end{align} where $ n\in\{5,6\}$. According to Peters, Top, and van der Vlugt \cite[Theorem 5.3]{PetersTopVlugt1992}, the  cusp form $ f_{3,15}(\tau)=\sum_{n=1}^\infty A_ne^{2\pi in\tau}$
is native to a   $K3$ surface   $\mathcal V_5$, in that $\#\mathcal Y_5(\mathbb F_p)= 1+p^2+p\big[ 16+4\big(\frac p3\big) \big]+A_p$ counts the number of rational points over the finite field $ \mathbb F_p$, for primes $p\notin\{3,5\}$. \big[Here, $ \big(\frac p3\big)$ is the Legendre symbol.\big] Furthermore, for primes $p\notin\{3,5\}$,
the local factors of the Euler product $ L(f_{3,15},s)=\prod_p L_p(f_{3,15},s)$ satisfy $ L_p(f_{3,15},s)=\big[1-A_{p}p^{-s}+\big( \frac{p}{15} \big)p^{2-2s}\big]^{-1}$ \cite[Proposition 4.1]{PetersTopVlugt1992}.
The variety $ \mathcal V_6$ is the Barth--Nieto quintic 3-fold \cite{BarthNieto1994,GritsenkoHulek1999,Hulek2001}.
 Its native cusp form $
f_{4,6}(\tau)=\sum_{n=1}^\infty B_ne^{2\pi in\tau}
$ is elucidated by Hulek, Spandaw, van Geeman, and van Straten  \cite[\S3]{Hulek2001}. For each prime $ p\geq5$, one has  enumerative property $ \#\mathcal Y_6(\mathbb F_p)= 1 + 50p + 50p
^2
+ p ^3-B_{p} $ and local factor $ L_p(f_{4,6},s)=\left( 1-B_{p} p^{-s}+p^{3-2s}\right)^{-1}$  for the Euler product $ L(f_{4,6},s)=\prod_p L_p(f_{4,6},s)$ \cite[\S3]{Hulek2001}.

These conjectural identities of Rodr\'iguez-\mbox{Villegas}  present non-trivial  generalizations
 to  previously established evaluations \cite[Appendix 1]{Boyd1981b} for $ \mathsf{m}_{n-2}\colonequals m\big(\sum^n_{j=1}u_j\big)=m\big(\sum^n_{j=1}\frac1{u_j}\big)= m\big(1+\sum^{n-1}_{j=1}x_j\big)$ up to $n=4$, where there was an interesting pattern that links  all these logarithmic Mahler measures  to the native $L$-functions for $ \mathcal V_n$.

     \subsection{Vacuum determinants and Broadhurst--Mellit  conjectures\label{subsec:BMdet_vac}}
In perturbative expansions of $2$-di\-men\-sion\-al quantum field theory \cite{BBBG2008}, we need to evaluate Feynman diagrams in the form of \textit{on-shell Bessel moments} \begin{align}
\IKM(a,b;2\ell-1)\colonequals \int_0^\infty [I_0(t)]^a[K_0(t)]^bt^{2\ell-1}\D t\label{eq:IKM_defn}
\end{align}for certain integers   $ a, b,\ell$. Here,  $ I_0(t)=\frac{1}{\pi}\int_0^\pi e^{t\cos\theta}\D\theta$ and $K_0(t)=\int_0^\infty e^{-t\cosh u}\D u $ are modified Bessel functions of the zeroth order.
When $a=0,b=n,\ell=1$ (resp.\  $a=1,b=n-1,\ell=1$), the corresponding Bessel moment is referred to as the vacuum diagram with $n-1$ loops (resp.\ the sunrise diagram with $n-2$ loops) \cite[\S1]{BBBG2008}.
Later on in this article, to facilitate discussions of Bessel moments and their generalizations, we will introduce a short-hand \begin{align}
\left\langle f,g\right\rangle\colonequals \int_0^\infty f(t)g(t)\D t,\label{eq:bracket_defn}
\end{align}so that $ \IKM(a,b;2\ell-1)=\big\langle I_0^aK_0^b,t^{2\ell-1}\big\rangle$ and so on.

During a collaboration with Anton Mellit in 2015 \cite[(4.3) and (5.8)]{BroadhurstMellit2016}, David Broadhurst  discovered numerically the closed forms of two $ 2\times 2$ determinants filled with Bessel moments, as recapitulated below.
\begin{conjecture}[Broadhurst--Mellit]\label{conj:BM}The following identities hold:\begin{align}\check{\mathsf M}_3\colonequals{}&\det
\begin{pmatrix*}[r]\left\langle K_{0}^{5},t\right\rangle & \left\langle K_{0}^{5},t^{3}\right\rangle \\[3pt]
\left\langle I_{0}^{2}K_{0}^{3},t\right\rangle & \left\langle I_{0}^{2}K_{0}^{3},t^{3}\right\rangle \\
\end{pmatrix*}=\frac{45}{8\pi^{2}}L(f_{3,15},4),\label{eq:BM_V5}\\\check{\mathsf M}_4\colonequals{}&\det
\begin{pmatrix*}[r]\left\langle K_{0}^{6},t\right\rangle & \left\langle K_{0}^{6},t^{3}\right\rangle \\[3pt]
\left\langle I_{0}^{2}K_{0}^{4},t\right\rangle & \left\langle I_{0}^{2}K_{0}^{4},t^{3}\right\rangle \\
\end{pmatrix*}=\frac{27}{4\pi^2}L(f_{4,6},5).\label{eq:BM_V6}
\end{align}\end{conjecture}\begin{remark}We note that
Conjectures \ref{conj:RV} and \ref{conj:BM} are equivalent to each other, since we already have   \cite[Theorem 1.3]{Zhou2017BMdet}  \begin{align}
\frac{15\sqrt{15}}{2\pi^3}\det
\begin{pmatrix*}[r]\left\langle K_{0}^{5},t\right\rangle & \left\langle K_{0}^{5},t^{3}\right\rangle \\[3pt]
\left\langle I_{0}^{2}K_{0}^{3},t\right\rangle & \left\langle I_{0}^{2}K_{0}^{3},t^{3}\right\rangle \\
\end{pmatrix*}={}&m\left( 1+\sum^4_{k=1}x_k \right),\label{eq:V5m}\\\frac{96}{\pi^4}\det
\begin{pmatrix*}[r]\left\langle K_{0}^{6},t\right\rangle & \left\langle K_{0}^{6},t^{3}\right\rangle \\[3pt]
\left\langle I_{0}^{2}K_{0}^{4},t\right\rangle & \left\langle I_{0}^{2}K_{0}^{4},t^{3}\right\rangle \\
\end{pmatrix*}={}&m\left( 1+\sum^5_{k=1}x_k \right),\label{eq:V6m}
\end{align}which are continuations of previously known relations between vacuum diagrams and logarithmic Mahler measures \cite[(118) and (119)]{Broadhurst2016}: $\frac{\sqrt{3}}{\pi}\left\langle K_{0}^{3},t\right\rangle=m(1+x_1+x_2)=\frac{3\sqrt{3}}{4\pi}L(\chi_{-3},2) $, $ \frac{4}{\pi^{2}}\left\langle K_{0}^{4},t\right\rangle=m(1+x_1+x_2+x_3)=\frac{7}{2\pi^{2}}\zeta(3)$, where $L(\chi_{-3},2)\colonequals\sum_{n=0}^\infty\big[\frac1{(3n+1)^{2}}-\frac1{(3n+2)^{2}}\big]$ and $\zeta(3)\colonequals \sum_{n=1}^\infty \frac{1}{n^{3}}$.\eor\end{remark}

Like the conjectures of Rodr\'iguez-\mbox{Villegas}, the determinant formulae of Broadhurst--Mellit were also galvanized by the arithmetic geometry of the varieties   $\mathcal V_5 $ and $ \mathcal V_6$. In addition, the  Broadhurst--Mellit  conjectures were encouraged by (erstwhile conjectural but currently proven) $ L$-value representations of sunrise diagrams.

 The vacuum diagram with $n-1$ loops is bridged to the projective variety  $\mathcal V_n$ [cf.\ \eqref{eq:Vn_defn}] by the following Schwinger representation \cite[\S8.1, (45)]{Broadhurst2013MZV}\begin{align}
2^{n-1}\left\langle K_{0}^{n},t\right\rangle=\int_{(0,\infty)^{n-1}}\frac{1}{\left(1+\sum_{j=1}^{n-1} x_j\right)\left(1+\sum_{j=1}^{n-1}\frac{1}{x_{j}} \right)}\prod_{ j=1}^{n-1}\frac{\D x_j}{x_j},
\end{align}where $ x_j=\frac{u_{j+1}}{u_1}$ for $j\in\mathbb Z\cap[1,n-1]$. In Feynman's pictorial language,  4-loop and 5-loop vacuum bubbles are represented by the following diagrams \cite[\S7]{Broadhurst2016}:\begin{align}
\dia{\put(-50,0){\line(1,0){100}}
\put(0,15){\circle{100}}
\put(0,-15){\circle{100}}
\put(50,0){\vtx}
\put(-50,0){\vtx}
}{}\!\!\!\!\!=2^4\big\langle K_{0}^{5},t\big\rangle,
\;\;\;\;\;
\dia{\put(0,14){\circle{100}}
\put(0,-14){\circle{100}}
\put(0,0){\circle{100}}
\put(50,0){\vtx}
\put(-50,0){\vtx}
}{}\!\!\!\!\!\!\!=2^5\big\langle K_{0}^{6},t\big\rangle,\end{align}where each internal line joining the two vertices corresponds to a factor of $ K_0(t)$ in \eqref{eq:IKM_defn}.

The sunrise diagram with $n-2$ loops  has the following integral representation in the Schwinger parameter space (see \cite[\S9.1, (54)]{Broadhurst2013MZV} or \cite[\S8, (8.5) and (8.11)]{Vanhove2014Survey}):\begin{align}
2^{n-2}\big\langle I_{0}^{}K_{0}^{n-1},t\big\rangle=\int_{(0,\infty)^{n-2}}\frac{1}{\left(1+\sum_{j=2}^{n-1} X_j\right)\left(1+\sum_{j=2}^{n-1}\frac{1}{X_j}\right)-1}\prod_{j=2}^{n-1}\frac{\D X_j}{X_j}.
\end{align}This is also  an integral over the variety $ \mathcal V_n$, as witnessed by an elimination of the projective coordinate $u_n$ through $\left( \sum_{j=1}^{n-1} u_j^{} \right)\left(\sum_{j=1}^{n-1} \frac{1}{u_{j}}\right)=1 $ and subsequent variable substitutions $ X_j=\frac{u_j}{u_1}$ for $ j\in\mathbb Z\cap[2,n-1]$. The Feynman diagrams for 3-loop and 4-loop sunrises are \cite[\S7]{Broadhurst2016}\begin{align}
\;\;\;\;\;
\;\;\;\;\;
\dia{\put(-100,0){\line(1,0){50}}
\put(50,0){\line(1,0){50}}
\put(0,15){\circle{100}}
\put(0,-15){\circle{100}}
\put(50,0){\vtx}
\put(-50,0){\vtx}
}{}\;\;=2^3\big\langle I_{0}^{}K_{0}^{4},t\big\rangle,
\;\;\;\;\;
\;\;\;\;\;
\dia{\put(-100,0){\line(1,0){200}}
\put(0,15){\circle{100}}
\put(0,-15){\circle{100}}
\put(50,0){\vtx}
\put(-50,0){\vtx}
}{}\;\;=2^4\big\langle I_{0}^{}K_{0}^{5},t\big\rangle,
\end{align}  where the factor $I_0(t)$ is represented by a pair of external legs.

The following relations between modular  $L$-values and non-vacuum on-shell Bessel moments are now proven (see \cite[\S7.1]{Broadhurst2016} and \cite[\S4]{Zhou2017WEF}):\begin{align}
\frac{\sqrt{15}\big\langle I_{0}^{}K_{0}^{4},t\big\rangle}{2\pi}={}&\big\langle I_{0}^{2}K_{0}^{3},t\big\rangle=\frac34L(f_{3,15},2)=\frac{3\pi}{2\sqrt{15}}L(f_{3,15},1),\\\big\langle I_{0}^{}K_{0}^{5},t\big\rangle={}&\frac{\pi^2}{3}\big\langle I_{0}^{3}K_{0}^{3},t\big\rangle=\frac{\pi^2}{2}L(f_{4,6},2),\label{eq:f46_a}\\\big\langle I_{0}^{2}K_{0}^{4},t\big\rangle={}&\frac{\pi^2}{2}L(f_{4,6},1)=\frac{3}{2}L(f_{4,6},3).\label{eq:f46_b}
\end{align}Note that these formulae involve special values of $L$-functions $ L(f_{k,N},s)$ within the critical strip  $ 0<\R s<k$. Thus,  up to rational factors, these critical $L$-value evaluations of on-shell Bessel moments are anticipated from Deligne's conjecture  \cite[\S8]{FresanSabbahYu2020b}  for the motives
 $ \mathrm M_{5}$ and $ \mathrm M_{6}$  associated with symmetric powers $\Sym^5\Kl_2 $ and $ \Sym^6\Kl_2$ of the Kloosterman sums. As analogs of on-shell Bessel moments in positive characteristic, the Kloosterman sums  offer   $p$-adic mechanisms for the local factors of the critical  $L$-values, in  the Fres\'an--Sabbah--Yu  framework \cite{FresanSabbahYu2018,FresanSabbahYu2020a}.

\subsection{Statement of results and plan of proofs\label{subsec:plan}}

In this note, we have two modest goals:\begin{itemize}

\item 
 A generalization of  \eqref{eq:V5m} and \eqref{eq:V6m} to arbitrarily sized vacuum determinants and logarithmic Mahler measures of arbitrarily many variables, via the Vanhove bridge (\S\ref{sec:master});\item  Alternative integral and series representations for $ L(f_{3,15},4)$,  via Eichler integrals (\S\ref{sec:arithV5}). 
\end{itemize} We will close by discussing some related problems in \S\ref{sec:disscussions}.

The organization of the main body\footnote{Both \S\ref{sec:master} and \S\ref{sec:arithV5} were written in 2021, shortly after the completion of  \cite{Zhou2020BRquad}. A human-generated proof of \eqref{eq:m_RV5}, \eqref{eq:m_RV6} and \eqref{eq:Mahler_f66} (independent of the Brunault--Wang approach \cite{BrunaultWang2026m5,BrunaultWang2026m4m7}) is underway. } (\S\S\ref{sec:master}--\ref{sec:arithV5}) will be described in the rest of this subsection.

\subsubsection{Vanhove bridge between Mahler measures and vacuum determinants}
As in our past works \cite{Zhou2017BMdet,Zhou2020BRquad}, \S\ref{sec:master} of this article  will draw on two major tools:  (1)~Wro\'nskian determinants involving off-shell Bessel moments;  and  (2)~Vanhove's differential operators acting on off-shell Bessel moments. (See Definitions \ref{defn:F}--\ref{defn:VanhoveL} for the precise meaning of these terminologies.)

By working with off-shell Bessel moments whose integrands involve the product of $ n$ Bessel functions, we are effectively targeting a pencil $ \widetilde{\mathcal V}_n(u)$ whose defining equation \begin{align}
\left(1+\sum_{j=2}^{n-1} X_j\right)\left(1+\sum_{j=2}^{n-1}\frac{1}{X_{j}} \right)-u=0\label{eq:defn_Vn(u)}
\end{align}contains a tunable parameter $ u\in\mathbb C$, instead of just a single variety $ \mathcal V_n=\widetilde{\mathcal V}_n(1)$. The kernel space of a given  Vanhove differential operator is spanned by several off-shell Bessel moments, which are linearly independent functions of $u$. Their specializations to $u=1$ bring us \textit{companion periods} (all being on-shell Bessel moments) defined on  $ \mathcal V_n=\widetilde{\mathcal V}_n(1)$.

Our major analytic
results about the pencil $ \widetilde{\mathcal V}_n(u)$ for generic $n$ are expounded in detail throughout the course of \S\ref{sec:master}, culminating in   the representation [see \eqref{eq:VacDetMahler} in Theorem \ref{thm:VnDet}] of
 $\mathsf  m_k\colonequals m\big( 1+\sum^{k+1}_{j=1}x_j \big)$ for every $k\in\mathbb Z_{>0}$ as  a computable multiple of a  $ \lfloor(k+1)/2\rfloor\times\lfloor(k+1)/2\rfloor $  vacuum determinant  $ \check {\mathsf M}_k$  [see \eqref{eq:vM_defn}, which mimics the $ 2\times 2$ determinants in  \eqref{eq:BM_V5} and \eqref{eq:BM_V6}], thereby generalizing \eqref{eq:V5m} and \eqref{eq:V6m}. Here, the symbol     $ \lfloor x\rfloor$ denotes the greatest integer less than or equal to $x$.
 As
in the original proofs of \eqref{eq:BM_V5} and \eqref{eq:BM_V6} in \cite[\S5]{Zhou2017BMdet}, we will connect Mahler measures to vacuum determinants through extensive exploitations of random walks  in the Euclidean plane $\mathbb R^2$.

\subsubsection{Modularity of Verrill's $K3 $ pencil and Eichler integrals for  $ L(f_{3,15},4)$}
In \S\ref{sec:arithV5}, we study the modular parametrization of Verrill's $K3 $ pencil  $ \widetilde {\mathcal V}_5(u)$   \cite{Verrill1996} and exploit the Chan--Cooper--Liaw expression \cite[(4.2) and (4.4)]{ChanCooperLiaw2008} of $[\eta(3\tau)\eta(5\tau)]^3$ and  $[\eta(\tau)\eta(15\tau)]^3$  as lattice sums.

The lattice sums bring us a series representation \\\begin{align}\begin{split}
L(f_{3,15},4)={}&\frac{1}{2}\sum_{\substack{m,n\in\mathbb Z\\m^2+n^{2}\neq0}}\frac{1}{\left\vert m+n \frac{1+i\sqrt{15}}{2} \right\vert^4\left(m+n \frac{1-i\sqrt{15}}{2}\right)^2}\\{}&-\frac{1}{54}\sum_{\substack{m,n\in\mathbb Z\\m^2+n^{2}\neq0}}\frac{1}{\left\vert m+n \frac{3+i\sqrt{15}}{6} \right\vert^4\left(m+n \frac{3-i\sqrt{15}}{6}\right)^2}.\label{eq:L(f,4)LS}
\end{split}
\end{align} 
With $ \mathscr F_6(\tau)\colonequals E_6(\tau )-E_6(2\tau )-27E_6(3 \tau )+27E_6(6 \tau )$ and  \begin{align} E_6(\tau)\colonequals \frac{945}{2\pi^{6}}\sum_{\substack{m,n\in \mathbb Z\\m^2+n^2\neq0}}\frac{1}{(m+n\tau)^{6}}\end{align}for $ \I\tau>0$, we convert \eqref{eq:L(f,4)LS} into an Eichler integral\begin{align}
6\left( \frac{\sqrt{15}}{2\pi} \right)^{5}L(f_{3,15},4)={}&\frac{\pi}{63i}\left[ \int_{\frac12+\frac{i}{2\sqrt{15}}}^{i\infty}\mathscr F_6(z)\D z+25 \int_{\frac12+\frac{i\sqrt{5}}{2\sqrt{3}}}^{i\infty}\mathscr F_6(z)\D z \right].\label{eq:L4_Eichler}
\end{align}

\section{Bessel moments, Mahler measures, and vacuum determinants \label{sec:master}}
In this section, we analyze  some definite integrals related to the pencil $ \widetilde{\mathcal V}_n(u)$ [defined in \eqref{eq:defn_Vn(u)}], namely the off-shell Bessel moments (cf.~\cite[(2.1) and (2.2)]{Zhou2017BMdet})\begin{align}
\begin{split}
\IvKM(a,n-a;2\ell-1|u)\colonequals {}&\int_{0}^\infty I_0\big(\sqrt{u}t\big)[I_0(t)]^{a-1}[K_{0}(t)]^{n-a}t^{2\ell-1}\D t\\\equiv{}&\big\langle I_0^{a-1}K_0^{n-a},I_0\big(\sqrt{u}t\big)t^{2\ell-1}\big\rangle,
\end{split}\label{eq:IvKM_defn}\\\begin{split}
\IKvM(a,n-a;2\ell-1|u)\colonequals {}&\int_{0}^\infty K_0\big(\sqrt{u}t\big)[I_0(t)]^{a}[K_{0}(t)]^{n-a-1}t^{2\ell-1}\D t\\\equiv{}&\big\langle I_0^{a}K_0^{n-a-1},K_0\big(\sqrt{u}t\big)t^{2\ell-1}\big\rangle,
\end{split}\label{eq:IKvM_defn}
\end{align} where $a$, $n-a$, and $\ell-1 $ are all non-negative integers. We begin by introducing some compact symbols in \S\ref{subsec:offshellBessel}, as replacements for  $\IvKM$ and $\IKvM$. In \S\ref{subsec:KluyverIKM}, we put these off-shell Bessel moments into the context of random walks in the Euclidean plane, thus paving the way for a determinant representation of each logarithmic Mahler measure  $m\left(1+\sum_{j=1}^{n+1}x_j\right)$ in \S\ref{subsec:MahlerVacDet}. As in \eqref{eq:V5m} and \eqref{eq:V6m}, our determinants will have entries in the form of on-shell vacua\begin{align}\IKM(0,n;2\ell-1)=\IvKM(0,n;2\ell-1|1)=\IKvM(0,n;2\ell-1|1),
\end{align}hence the name ``vacuum determinants''. \subsection{Off-shell Bessel moments and Vanhove interpolations\label{subsec:offshellBessel}}We first need to fix some notations.

\begin{definition}[Off-shell Bessel moments]\label{defn:F}Akin to \cite[(1.7)]{Zhou2020BRquad}, we set \textit{off-shell Bessel moments} as\footnote{We use the letter $k$ as a generic index, in place of the letter $m$ (as in \cite{Zhou2020BRquad}), for two reasons: (1)~The letter $m$ is more frequently used for logarithmic Mahler measures in the current work; (2)~The letter $k$ is consistent with the notation for the weight of the modular form $ f_{k,N}$ used in the $L$-value representation of on-shell Feynman diagrams.   }\begin{align}
F^{\ell}_{k,j}(u)\colonequals \begin{cases}{}\big\langle K_0^{k+1},K_0\big(\sqrt{u}t\big)t^{2\ell-1}\big\rangle,&j=0,\\\big\langle K_0^{k+1},I_0\big(\sqrt{u}t\big)t^{2\ell-1}\big\rangle,&j=\SunRise,\\\Big\langle K_0^{k},\frac{I_0(\sqrt{u}t)K_0+(k+1)K_0(\sqrt{u}t)I_0}{k+2}t^{2\ell-1}\Big\rangle, & j=1, \\
\big\langle I_{0}^{j-1}K_0^{k+2-j},I_0\big(\sqrt{u}t\big)t^{2\ell-1}\big\rangle, & j\in\mathbb Z\cap\left[2,\left\lfloor \frac{k}{2} \right\rfloor+1\right] ,\\
\Big\langle I_{0}^{j-\left\lfloor \frac{k}{2} \right\rfloor}K_0^{{k+\left\lfloor \frac{k}{2} \right\rfloor+1-j}},K_0\big(\sqrt{u}t\big)t^{2\ell-1}\Big\rangle, & j\in\mathbb Z\cap\left[\left\lfloor \frac{k}{2} \right\rfloor+2,k\right],  \\
\end{cases}\label{eq:Fmj_defn}
\end{align} where $  k\in\mathbb Z_{>0},u\in(0,1)$. When the \textit{on-shell limit }$ \lim_{u\to1^-}F^{\ell}_{k,j}(u)$ exists, its value is denoted by $F^{\ell}_{k,j}(1)$. Likewise, for any $ u>1$, the notation $ F^{\ell}_{k,j}(u)$ analytically continues \eqref{eq:Fmj_defn}, whenever its defining integral converges. We also write $ F_{k,j}(u)$ for $F^{1}_{k,j}(u)$. In particular, the symbol $ F_{k,\SunRise}(u)$ denotes a $k$-loop sunrise\footnote{The symbol $\SunRise$ is intended to be read as either  ``half'' or ``sunrise''.} whose off-shell parameter is marked on a pair of external legs, corresponding to $I_0\big(\sqrt{u}t\big)$.\end{definition}

\begin{definition}[Some special determinants]
The  Wro\'nskian determinant $ W[g_1(u),\dots,g_M(u)]$ is defined as $\det(D^{i-1}g_{j}(u))_{1\leq i,j\leq M}$, where  $D^n$ stands for the $n$-th order derivative in the variable $u$, and $ D^0f(u)=f(u)$. We have two families of determinants filled with on-shell Bessel moments:\begin{align}
\mathsf M_k\colonequals{}&\det(F_{k,j}^{\ell}(1))_{1\leq j,\ell\leq\lfloor(k+1)/2\rfloor},\\
\check {\mathsf M}_k\colonequals{}&\det(F_{k,j}^\ell(1))_{\ell\in\mathbb Z\cap[1,\lfloor(k+1)/2\rfloor],j\in\mathbb Z\cap(\{0\}\cup[2,\lfloor(k+1)/2\rfloor])},\label{eq:vM_defn}
\end{align} with $ \check {\mathsf M}_k,k\in\mathbb Z_{>0}$  being the family of \textit{on-shell vacuum determinants}. The \textit{off-shell   vacuum determinants\footnote{This notation is compatible with our conventions in \cite[\S5]{Zhou2017BMdet}, where we used $ \check \varOmega_{3}(u)$ for $ \check {\mathsf{\Omega}}_{3}(u)$ and $ \check \omega_{4}(u)$ for $ \check {\mathsf{\Omega}}_{4}(u)$.}} refer to \begin{align}\begin{split}
\check {\mathsf{\Omega}}_k(u)\colonequals{}&\det(D^{i-1}F_{k,j}(u))_{i\in\mathbb Z\cap[1,k],j\in\mathbb Z\cap(\{0\}\cup[2,k])}\\\equiv{}& W[F_{k,0}(u),F_{k,2}(u),\dots,F_{k,k}(u)]\end{split}\label{eq:vOmega_defn}
\end{align} for $k\in\mathbb Z_{>0},u \in(0,1)$. Here, all the row and column indices are placed in ascending order, even when they are not consecutive integers. \end{definition}
\begin{definition}[Vanhove operators]\label{defn:VanhoveL}
We define the $k$-th order Vanhove operator $ \widetilde L_k=\sum_{j=0}^k\ell_{k,j}(u)D^j$  (where $ \ell_{k,j}(u)\in\mathbb Z[u]$) as the unique holonomic annihilator of  $ \{F_{k,j}(u),u\in(0,1)|j\in\mathbb Z\cap[1,k]\} $ satisfying \begin{align} \ell_{k,k}(u)= u^{\left\lfloor\frac {k+1}2\right\rfloor}\prod _{s=1}^{\left\lfloor \frac{k}{2}\right\rfloor +1} \left[u-\left(2 s-\frac{1+(-1)^{k}}{2} \right)^2\right]\equalscolon\mathcal L_k(u).\label{eq:Lm_poly}\end{align}See  \cite[\S3.6.1]{Vanhove2019}, \cite[\S3.6.1]{Vanhove2020}, or \cite[Proposition 2.1]{Zhou2020BRquad} for explicit formulae of all the polynomials $\ell_{k,j}(u)$. \end{definition}\begin{remark}Similar to our earlier verifications of the Broadhurst--Mellit determinant formulae \cite{Zhou2017BMdet} and the Broadhurst--Roberts quadratic relations \cite{Zhou2020BRquad}, our current work tackles on-shell problems by generalizing them to off-shell scenarios. We refer to such techniques
as \textit{Vanhove's off-shell interpolations}, since they are the brainchildren of  Vanhove, whose work on the mixed Hodge structure of Feynman diagrams \cite{Vanhove2014Survey} had ushered in the Vanhove family of  operators $ \widetilde L_k,k\in\mathbb Z_{>0}$  for the first time. For each $ n\in\mathbb Z_{>2}$, the Vanhove operator $ \widetilde L_{n-2}$ acts on the pencil $ \widetilde{\mathcal V}_n(u),u\in(0,1)$, which channels from $ \mathcal V_{n-1}$ to $ \mathcal V_n$. \eor\end{remark}

The ultimate goal for the rest of this section is to   generalize \eqref{eq:V5m}--\eqref{eq:V6m} into\begin{align}\mathsf{m}_k\colonequals
m\left(1+\sum_{j=1}^{k+1}x_j\right)=\frac{\sqrt{r_k}}{{\pi ^{\sum_{n=1}^k \left\lfloor \frac{n+3}{4}\right\rfloor }}}\check {\mathsf M}_k\label{eq:mM_conv}
\end{align}for every $ k\in\mathbb Z_{>0}$, where   $r_k$ is an explicitly computable rational number [see \eqref{eq:VacDetMahler} for details].

\subsection{Planar random walks and Bessel moments\label{subsec:KluyverIKM}}In this subsection, we will frequently deal with the  zeroth-order Bessel function of the first kind \begin{align} J_0(t)\equiv I_0(it)\colonequals{}&\frac{2}{\pi}\int_0^{\pi/2}\cos(t\cos\varphi)\D\varphi,& t>{}&0.\intertext{It has a  companion, namely the  zeroth-order Bessel function of the second kind     } Y_0(t)\colonequals{}&-\frac{2}{\pi}\int_0^\infty\cos(t\cosh x)\D x,& t>{}&0.\end{align} For $ |\arg z|<\pi$, both $J_0(z)$ and $Y_0(z)$ are definable by analytic continuations from the positive $\R z$-axis.
\subsubsection{Kluyver's densities for planar random walks}
Consider a random walker in the Euclidean plane, who aims at uniformly random directions while taking each step. The distance $x$ traveled by this planar uniform random walker after  $n$ independent steps of unit lengths is governed by Kluyver's probability density function \cite{Kluyver1906} \begin{align} p_n(x)\colonequals\int_0^\infty J_0(xt)[J_0(t)]^nxt\D t\equiv\big\langle J_0^n,J_0(xt)xt\big\rangle,\quad x\in(0,\infty)\smallsetminus\mathbb Z,\end{align}where $ n\in\mathbb Z_{>1}$. The integral on the right-hand side of  the last equation vanishes for $ x\in(n,\infty)$, according to the statistical interpretation of $p_n(x)$.

As noted by Borwein--Straub--Wan--Zudilin \cite[\S6.1]{BSWZ2012} and Straub--Zudilin \cite[\S\S3--7]{StraubZudilin2018}, Kluyver's probability densities $ p_n(x)$ are essential to quantitative characterizations of  the  logarithmic Mahler measures  \begin{align}\mathsf{m}_{n-2}\colonequals m\left(1+\sum_{j=1}^{n-1}x_j\right)=\int_0^n p_n(x)\log x\D x\end{align} for all $ n\in\mathbb Z_{>1}$.

\subsubsection{Kluyver's densities via Bessel moments}
 In the proposition below, we express\begin{align}
\begin{split}
\frac{p_{k+1}\big(\sqrt{u}\big)}{\sqrt{u}}={}&\int_0^\infty J_0\big(\sqrt{u}t\big)[J_0(t)]^{k+1}t\D t\\\equiv{}&\big\langle J_0^{k+1},J_0\big(\sqrt{u}t\big)t\big\rangle,\quad k\in\mathbb Z_{>0} ,u\in(0,1)
\end{split}
\end{align}
as a linear combination of off-shell Bessel moments $ \{F_{k,j}(u),u\in(0,1)|j\in\mathbb Z\cap[1,k]\}$, to prepare us for both the Vanhove interpolation from $ \check {\mathsf M}_{k-1}$ to $\check {\mathsf M}_k $  and a systematic understanding for the family of logarithmic Mahler measures  $\mathsf{m}_{n-2},n\in\mathbb Z_{>1}$.

\begin{proposition}[Kluyver densities via off-shell Bessel moments]\label{prop:KluyverFeynman}For $ k\in\mathbb Z_{>0} ,u\in(0,1)$, we have\footnote{Hereafter, we have $ \delta_{k,n}=1$ if $k=n$ and $ \delta_{k,n}=0$ otherwise.} {\allowdisplaybreaks\begin{align}\begin{split}&
\frac{2^{k-1}(k+2)\pi^{k+1}}{(k+1)!}\frac{p_{k+1}\big(\sqrt{u}\big)}{\sqrt{u}}\\={}&\frac{\frac{1-(-1)^k}{2} (k+1)+1 }{\left(2^{-\left\lfloor \frac{k}{2}\right\rfloor }\left\lfloor \frac{k+1}{2}\right\rfloor !\right)^2}\sum_{b=1}^{\left\lfloor \frac k2\right\rfloor+1} \frac{1+(-1)^{b+k}}{(-1)^{\left\lfloor \frac{b}{2}-\frac{1+(-1)^k}{4} \right\rfloor }}\frac{b [1+(k+1) \delta _{1,b}]}{k+2-b}\binom{\left\lfloor \frac{k}{2}\right\rfloor +1}{b}\frac{F_{k,b}(u)}{\pi^{1-b}}\\{}&+\frac{1-(-1)^{k}}{2}\frac{k+2}{\left(2^{-\left\lfloor \frac{k}{2}\right\rfloor }\left\lfloor \frac{k+1}{2}\right\rfloor !\right)^2}\sum^{k}_{b=\left\lfloor \frac k2\right\rfloor+2} \frac{1+(-1)^{b-\frac{k+1}{2}}}{(-1)^{\left\lfloor \frac{b}{2}-\frac{k+1}{4}\right\rfloor }}\binom{\left\lfloor\frac{k+1}{2}\right\rfloor}{b+1-\left\lfloor\frac{k+1}{2}\right\rfloor }\frac{F_{k,b}(u)}{\pi^{\left\lfloor \frac{k}{2} \right\rfloor+1-b}}.
\end{split}\label{eq:Kluyver_IKM}\end{align}}Here, $ \binom{n}{j}=\frac{n!}{j!(n-j)!}$ are binomial coefficients defined for $ n\in\mathbb Z_{\geq0},j\in\mathbb Z\cap[0,n]$; we have $ \binom nj=0$ if $n\in\mathbb Z_{\geq0},j\in\mathbb Z\smallsetminus[0,n] $. \end{proposition}
\begin{proof}We start by studying a family of homogenous polynomials for formal variables $ J$ and $Y$:\begin{align}
\begin{split}\mathsf P_k(J,Y)\colonequals{}& \frac{(-1)^k \left(\left\lfloor \frac{k}{2}\right\rfloor +1\right)!}{(-2)^{\left\lfloor \frac{k+1}{2}\right\rfloor } \left(2 \left\lfloor \frac{k}{2}\right\rfloor +1\right)\text{!!}}J^{k+1}+\frac{1-(-1)^k}{2} \frac{(-1)^{\frac{k+1}{2}}}{2^{\frac{k+1}{2}}}\left(\frac{J^2+Y^2}{2} \right)^{\frac{k+1}{2}}\\{}&+\sum _{b=1}^{\left\lfloor \frac{k}{2}\right\rfloor +1} \frac{(-1)^{b}b}{k+2-b}
 \binom{\left\lfloor \frac{k}{2}\right\rfloor +1}{b}J^{b-1}\left[ \left(\frac{J+i Y}{2} \right)^{k+2-b}+\left(\frac{J-i Y}{2} \right)^{k+2-b} \right],\end{split}\end{align}
where $ \deg \mathsf P_k(J,Y)=k+1\in\mathbb Z_{>1}$. Direct computations reveal that  \begin{align}\begin{split}
\frac{\partial \mathsf P_k(J,Y)}{\partial Y}={}&\frac{1-(-1)^k}{2} \frac{(-1)^{\frac{k+1}{2}}}{2^{\frac{k+1}{2}}}\frac{(k+1)Y}{2}\left(\frac{J^2+Y^2}{2} \right)^{\frac{k-1}{2}}\\{}&+i\sum _{b=1}^{\left\lfloor \frac{k}{2}\right\rfloor +1} \frac{(-1)^{b}b}{2}
 \binom{\left\lfloor \frac{k}{2}\right\rfloor +1}{b}J^{b-1}\left[ \left(\frac{J+i Y}{2} \right)^{k+1-b}+\left(\frac{J-i Y}{2} \right)^{k+1-b} \right]\end{split}
\end{align}vanishes identically (by a consequence of the binomial theorem), so $ \mathsf P_k(J,Y)$ must be a constant multiple of $ J^{k+1}$:
\begin{align}
\begin{split}\mathsf P_k(J,Y)={}& \frac{(-1)^k \left(\left\lfloor \frac{k}{2}\right\rfloor +1\right)!}{(-2)^{\left\lfloor \frac{k+1}{2}\right\rfloor } \left(2 \left\lfloor \frac{k}{2}\right\rfloor +1\right)\text{!!}}J^{k+1}+\frac{1-(-1)^k}{2} \frac{(-1)^{\frac{k+1}{2}}}{2^{{k+1}}}J^{k+1}\\{}&+\frac{J^{k+1}}{2^{k+1}}\sum _{b=1}^{\left\lfloor \frac{k}{2}\right\rfloor +1} \frac{(-2)^{b}b}{k+2-b}
 \binom{\left\lfloor \frac{k}{2}\right\rfloor +1}{b}.\end{split}\label{eq:Pk_Jpoly}\end{align}
 To evaluate the last sum over $b\in\mathbb Z\cap\left[1,\left\lfloor \frac{k}{2}\right\rfloor+1\right]$, we exploit an elementary fact that\begin{align}
\frac{b}{k+2-b}
 \binom{\left\lfloor \frac{k}{2}\right\rfloor +1}{b}=-\frac{\left(\left\lfloor \frac{k}{2}\right\rfloor +1\right)!}{2^{\left\lfloor \frac{k+1}{2}\right\rfloor } \left(2 \left\lfloor \frac{k}{2}\right\rfloor +1\right)\text{!!}}\sum _{s=1}^{\left\lfloor \frac{k}{2}\right\rfloor +1} (-1)^s \binom{k+1}{\left\lfloor \frac{k+1}{2}\right\rfloor +s} \binom{\left\lfloor \frac{k}{2}\right\rfloor +1-s}{b-1}
\end{align}for $b\in\mathbb Z\cap\left[1,\left\lfloor \frac{k}{2}\right\rfloor+1\right]$, so as to convert it into\footnote{Since $ \binom nj=0$ for $ n\in\mathbb Z_{\geq0}$ and $ j\in\mathbb Z\smallsetminus[0,n]$, one sees that $ \sum _{b=1}^{\left\lfloor k/2\right\rfloor +1} (-2)^{b}\binom{\left\lfloor k/2\right\rfloor +1-s}{b-1}=\sum _{b=1}^{\left\lfloor k/2\right\rfloor +2-s}(-2)^{b}\binom{\left\lfloor k/2\right\rfloor +1-s}{b-1}=-2(-1)^{\left\lfloor k/2\right\rfloor +1-s} $.} \begin{align}\begin{split}&
\frac{(-1)^{\left\lfloor \frac{k}{2}\right\rfloor +1 }\left(\left\lfloor \frac{k}{2}\right\rfloor +1\right)!}{2^{\left\lfloor \frac{k+1}{2}\right\rfloor -1} \left(2 \left\lfloor \frac{k}{2}\right\rfloor +1\right)\text{!!}}\sum _{s=1}^{\left\lfloor \frac{k}{2}\right\rfloor +1} \binom{k+1}{\left\lfloor \frac{k+1}{2}\right\rfloor +s}\\={}&\frac{(-1)^{\left\lfloor \frac{k}{2}\right\rfloor +1 }\left(\left\lfloor \frac{k}{2}\right\rfloor +1\right)!}{2^{\left\lfloor \frac{k+1}{2}\right\rfloor -1} \left(2 \left\lfloor \frac{k}{2}\right\rfloor +1\right)\text{!!}}\left[ 2^k-\frac{1-(-1)^k}{2}\frac{ 2^{\left\lfloor \frac{k}{2}\right\rfloor } \left(2 \left\lfloor \frac{k}{2}\right\rfloor +1\right)\text{!!}}{ \left(\left\lfloor \frac{k}{2}\right\rfloor +1\right)!} \right].
\end{split}\end{align}Thus, the right-hand side of \eqref{eq:Pk_Jpoly} is equal to zero.

With a  family of combinatorial identities $ \mathsf P_k(J,Y)=0,k\in\mathbb Z_{>0}$ in hand,  we turn to  the vanishing integral\begin{align}
0=\int_0^\infty J_0\big(\sqrt{u}t\big)\mathsf P_{k}(J_0(t),Y_0(t))t\D t.
\end{align}  Recall that the cylindrical Hankel functions $ H_0^{(1)}(z)=J_0(z)+iY_0(z)$ and $ H_0^{(2)}(z)=J_0(z)-iY_0(z)$ have asymptotic behavior \begin{align}
\left\{\begin{array}{@{}c}
H_0^{(1)}(z)=\sqrt{\frac{2}{\pi z}}e^{+i\left(z-\frac{\pi}{4}\right)}\left[1+O\left( \frac{1}{|z|} \right)\right] \\
H_0^{(2)}(z)=\sqrt{\frac{2}{\pi z}}e^{-i\left(z-\frac{\pi}{4}\right)}\left[1+O\left( \frac{1}{|z|} \right)\right] \\
\end{array}\right.\label{eq:H0H1_asykpt}
\end{align} as  $ |z|\to\infty,-\pi<\arg z<\pi$. When $ k+2-b$ is odd,  closing the contour upwards while invoking Jordan's lemma, we have \begin{align}\begin{split}
0={}&\int_{i0^+-\infty}^{i0^++\infty}J_0\big(\sqrt{u}z\big)[J_{0}(z)]^{b-1}[H_0^{(1)}(z)]^{k+2-b}z\D z\\={}&\int_0^\infty J_0\big(\sqrt{u}t\big)[J_{0}(t)]^{b-1}\big\{[J_{0}(t)+iY_{0}(t)]^{k+2-b}+[J_{0}(t)-iY_{0}(t)]^{k+2-b}\big\}t\D t,\end{split}\label{eq:Bj_even}
\end{align}for $ b\in\mathbb Z\cap\left[1,\left\lfloor \frac{k}{2}\right\rfloor+1\right]$  and $u\in(0,1)$, because  \begin{align} J_0(t)=J_0(-t),\quad  H_0^{(1)}(\pm t+i0^+)=\pm J_0(t)+iY_0(t)\label{eq:JHflip}\end{align} for $t>0$. When $ k+2-b$ is even, rotating the contour $90^\circ $ degrees clockwise from the positive $\I z$-axis to the positive $\R z$-axis, while appealing again to Jordan's lemma, we have {\allowdisplaybreaks\begin{align}\begin{split}&-(-1)^{\frac{k+2-b}{2}}\int_0^{\infty}I_0\big(\sqrt{u}t\big)[I_{0}(t)]^{b-1}\left[\frac{2K_{0}(t)}{\pi}\right]^{k+2-b}t\D t\\
={}&\R\int_0^{i\infty}J_0\big(\sqrt{u}z\big)[J_{0}(z)]^{b-1}[H_0^{(1)}(z)]^{k+2-b}z\D z\\={}&\R\int_0^{\infty}J_0\big(\sqrt{u}t\big)[J_{0}(t)]^{b-1}[H_0^{(1)}(t)]^{k+2-b}t\D t\\={}&\frac{1}{2}\int_0^\infty J_0\big(\sqrt{u}t\big)[J_{0}(t)]^{b-1}\big\{[J_{0}(t)+iY_{0}(t)]^{k+2-b}+[J_{0}(t)-iY_{0}(t)]^{k+2-b}\big\}t\D t\end{split}
\end{align}}for $ b\in\mathbb Z\cap\left[1,\left\lfloor \frac{k}{2}\right\rfloor+1\right]$  and $u\in(0,1)$,  because $ J_0(it)=I_0(t),H_0^{(1)}(it)=-\frac{2i}{\pi}K_0(t)$ for $ t>0$.

Gathering information from the last paragraph, we have verified  \eqref{eq:Kluyver_IKM} for all even  $k\in2\mathbb Z_{>0}$. In such cases,  the right-hand side of   \eqref{eq:Kluyver_IKM} is a $ \mathbb Q$-linear combination of $\pi^{b-1} F_{k,b}(u)$ involving only  even numbers  $b$ within the range $ \mathbb Z\cap\left[2,\frac{k}{2}+1\right]$. (A qualitative version of   \eqref{eq:Kluyver_IKM} for even  $k\in2\mathbb Z_{>0}$ was the subject of \cite[Theorem 5.1]{Zhou2017PlanarWalks}.)

If $k=2n-1\in\mathbb Z_{>0}$ is odd, then we need to handle an extra term in $ \mathsf P_k(J,Y)$ proportional to $ (J^2+Y^2)^{\frac{k+1}{2}}=(J^2+Y^2)^n$. As in \cite[(2.56) and (2.57)]{Zhou2020BRquad}, we consider {\allowdisplaybreaks\begin{align}\begin{split}&
\R\left\{i\left( \frac{2}{\pi} \right)^{n+1}\int_0^\infty K_0\big(\sqrt{u}t\big)[K_0(t)]^n[K_0(t)-\pi i I_0(t)]^{n}t\D t\right\}\\={}&\R\int_0^{i\infty}H_0^{(1)}\big(\sqrt{u}z\big)\left[\frac{\pi}{2}H^{(1)}_0(z)H^{(2)}_0(z)\right]^nz\D z\\={}&\R\int_0^{\infty}H_0^{(1)}\big(\sqrt{u}t\big)\left[\frac{\pi}{2}H^{(1)}_0(t)H^{(2)}_0(t)\right]^nt\D t\\={}&\left( \frac{\pi}{2} \right)^n\int_0^{\infty}J_{0}\big(\sqrt{u}t\big)\left\{[J_{0}(t)]^{2}+[Y_{0}(t)]^{2}\right\}^nt\D t,\end{split}
\end{align}}which accounts for the binomial pre-\-factors of $ F_{k,b}(u),b\in\mathbb Z\cap\left(\{1\}\cup\left[\left\lfloor \frac k2\right\rfloor+2,k\right]\right)$ on the right-hand side of   \eqref{eq:Kluyver_IKM}.   \end{proof}\begin{corollary}[Kluyver densities as off-shell determinants]For $ k\in\mathbb Z_{>1} ,u\in(0,1)$, we have\begin{align}\begin{split}&\frac{2^{k-1}(k+2)\pi^{k+1}}{(k+1)!}\frac{p_{k+1}\big(\sqrt{u}\big)}{\sqrt{u}}
\\={}&\frac{\pi ^{1+\left(\left\lfloor \frac{k}{2}\right\rfloor -k+1\right) \left\lfloor \frac{k}{2}\right\rfloor }}{(-1)^{k }\Lambda_k}\frac{|\mathcal L_{k}(u)|^{k/2}}{\mathcal L_{k}(u)}\det(D^{i-1}F_{k,j}(u))_{i\in\mathbb Z\cap[1,k-1],j\in\mathbb Z\cap[2,k]},\end{split}\label{eq:Kluyver_det}
\end{align}where the polynomial $\mathcal  L_k(u) $ is given by \eqref{eq:Lm_poly}, and \begin{align}
\Lambda_k\colonequals\frac{k+1}{k+2}\frac{\smash[t]{(-1)^{\left\lfloor k/4\right\rfloor }}}{2^{ k(k-1)/2}}\frac{[(k+1)!]^k}{\prod _{n=1}^{k+1} n^n}.\label{eq:Lambda_m_defn}
\end{align}\end{corollary}
\begin{proof}From \cite[(2.36), (2.37), (3.58), (3.61)]{Zhou2020BRquad},  we know that the right-hand sides of    \eqref{eq:Kluyver_IKM} and \eqref{eq:Kluyver_det} are equal. So must be their left-hand sides. \end{proof} \subsection{Mahler measures via vacuum determinants\label{subsec:MahlerVacDet}}The  proof of \eqref{eq:mM_conv}---the ``ultimate goal'' announced at the end of \S\ref{subsec:offshellBessel}---will be based on    two observations: (1)~The logarithmic Mahler measures satisfy a recursion  that derives from a formula of Broadhurst [see \eqref{eq:BroadhurstMahler} and \eqref{eq:m_relay} below]; (2)~The {off-shell   vacuum determinant} $\check {\mathsf{\Omega}}_k(u),u \in(0,1) $ interpolates between $ \check {\mathsf M}_{k-1}$ and $ \check {\mathsf M}_{k}$ [see \eqref{eq:vOmega_int_repn} and \eqref{eq:vOmega_1} below], via an  inhomogeneous  differential equation [see \eqref{eq:D1vOmega} below].

\subsubsection{Broadhurst's recursion for Mahler measures}
 Broadhurst's identity    (see \cite[(9)]{Broadhurst2009}, \cite[last formula on p.~978 and penultimate formula on p.~981]{BSWZ2012}, as well as  \cite[(122)]{Broadhurst2016})
\begin{align}
\mathsf{m}_{n-2}\colonequals m\left(1+\sum_{j=1}^{n-1}x_j\right)=-\gamma_{0}+\log 2-n\int_0^\infty J_{1}(t)[J_0(t)]^{n-1}\log t\D t\label{eq:BroadhurstMahler}
\end{align}reduces a  multiple integral \eqref{eq:mP_defn} on $ \mathbb T^{n-1}$ to a single integral over $ (0,\infty)$.  Here,  $ \gamma_{0}$ is the Euler--Mascheroni constant, and  $ J_1(x)=-\D J_0(x)/\D x$.
 We can recast \eqref{eq:BroadhurstMahler} into\begin{align}
m\left(1+\sum_{j=1}^{n}x_j\right)-m\left(1+\sum_{j=1}^{n-1}x_j\right)=\int_{0}^\infty\frac{1-J_0(t)}{t}[J_0(t)]^n\D t,\label{eq:m_relay}
\end{align}using integration by parts. This completes the recursion step from $\mathsf{m}_{k-1} $ to $ \mathsf{m}_{k}$.
\subsubsection{Vanhove's  interpolation for vacuum determinants}
In the next theorem, we show how to perform Vanhove's  interpolation  from $ \check {\mathsf M}_{k-1}$ to $ \check {\mathsf M}_{k}$   with the off-shell vacuum determinants  $ \check{\mathsf \Omega}_k(u)$ defined  in \eqref{eq:vOmega_defn}.

\begin{theorem}[Vacuum determinants and Mahler measures]\label{thm:VnDet} Denote the Broadhurst--Mellit determinant formulae (proposed in \cite[Conjectures 4 and 7]{Broadhurst2016}, verified in \cite{Zhou2017BMdet}) by \begin{align}\begin{split}
\mathsf M_k\colonequals{}&\det(F_{k,j}^{\ell}(1))_{1\leq j,\ell\leq\lfloor(k+1)/2\rfloor}= \begin{cases}\prod_{j=1}^n\frac{(2j)^{n-j}\pi^j}{\sqrt{(2j+1)^{2j+1}}}, & k=2n-1 \\
\frac{2\pi^{(n+1)^2/2}}{\Gamma\left(\frac{n+1}{2}\right)}\prod_{j=1}^{n+1}\frac{(2j-1)^{n+1-j}}{(2j)^j}, & k=2n \\
\end{cases}\\={}&\left[\frac{1-(-1)^k}{2}+\frac{1+(-1)^k}{2}\frac{2^{\left\lfloor \frac{k}{4}\right\rfloor +1}}{ \big(\frac{k}{2}-1\big)!!}\right][(k+1)!!]^{\frac{k+1}{2}}\prod _{m=1}^{k+2} \frac{\pi ^{\left\lfloor \frac{m+1}{4}\right\rfloor }}{m^{m/2}} \end{split}\label{eq:detMdetN}
\end{align}  for $ k\in\mathbb Z_{>2}$. Define $ \check{\mathsf M}_k$ as in \eqref{eq:vM_defn}. Set $\mathcal  L_k(u) $ as in \eqref{eq:Lm_poly}.
We have the following integral representation\begin{align}\begin{split}
|\mathcal L_{k}(u)|^{k/2}\check {\mathsf{\Omega}}_k(u)={}&\frac{[(k+1)!!]^{k}(-1)^{\left\lfloor \frac{k}{4} \right\rfloor}}{2^{\left\lfloor \frac{k}{2}\right\rfloor  \left(2 \left\lfloor \frac{k+1}{2}\right\rfloor -1\right)}}\left\{ \frac{1+(-1)^k}{2}+\frac{1-(-1)^k}{2}\frac{\left[\Gamma \big(\frac{k+1}{4}\big)\right]^2}{4}\right\} {\mathsf M}_{k-1}\check{\mathsf M}_{k-1}\\{}&-\frac{(k+2)\Lambda_k}{4\pi ^{\left\lfloor \frac{k}{2}\right\rfloor  \left(\left\lfloor \frac{k}{2}\right\rfloor -k+1\right)-k}}\int_0^u\frac{p_{k+1}\big(\sqrt{\upsilon}\big)}{\sqrt{\upsilon}}\log \upsilon\D v\end{split}\label{eq:vOmega_int_repn}
\end{align}  and limit behavior\begin{align}\begin{split}&
\lim_{u\to1^-}|\mathcal L_{k}(u)|^{k/2}\check {\mathsf{\Omega}}_k(u)\\={}&\frac{(k+2)^{k/2} (k{!!})^k (-1)^{\left\lfloor \frac{k}{4}\right\rfloor }}{2^{k \left\lfloor \frac{k}{2}\right\rfloor }}\left[ \frac{1-(-1)^k}{2} + \frac{1+(-1)^k}{2}\frac{\big(\frac{k}{2}-1\big)!}{2} \right]\mathsf M_{k-2}\check{\mathsf M}_k.\end{split}\label{eq:vOmega_1}
\end{align}As a result, the following identity is true for $ n\in\mathbb Z_{>0}$:\begin{align}\begin{split}
\frac{m\left(1+\sum_{j=1}^{n+1}x_j\right)}{\check{\mathsf M}_n}={}&\left[\frac{1-(-1)^n}{2}+\frac{1+(-1)^n}{2} 2^{\left\lfloor \frac{n-2}{4}\right\rfloor } \left\lfloor \frac{n-2}{2}\right\rfloor !!\right]\\&\times \left(\frac{n+2}{4^{\left\lfloor \frac{n}{2}\right\rfloor }}\right)^{n/2}\left(\frac{n!!}{n!}\right)^n\left[2^n (n-1)!!\right]^{\frac{n-1}{2}}\prod _{m=1}^n \frac{m^{m/2}}{\pi ^{\left\lfloor \frac{m+3}{4}\right\rfloor }}.\label{eq:VacDetMahler}
\end{split}\end{align}\end{theorem}
\begin{proof}With the techniques of integration by parts in \cite[Proposition 5.3]{Zhou2017BMdet}, we can show that \begin{align}\widetilde L_k F_{k,0}(u)
=\frac{(k+1)!}{2^{k+1}}\log u.\label{eq:Lk_vac}
\end{align}Therefore, we have \begin{align}\begin{split}&
D^1[|\mathcal L_{k}(u)|^{k/2}\check {\mathsf{\Omega}}_k(u)]\\={}&\frac{(k+1)!\log u}{(-2)^{k+1}}\frac{|\mathcal L_{k}(u)|^{k/2}}{\mathcal L_{k}(u)}\det(D^{i-1}F_{k,j}(u))_{i\in\mathbb Z\cap[1,k-1],j\in\mathbb Z\cap[2,k]},\end{split}\label{eq:D1vOmega}
\end{align}according to the relation $ \widetilde L_k=\mathcal L_{k}(u)D^k+\frac{k}{2}[D^1\mathcal L_{k}(u)]D^{k-1}+\sum_{j=0}^{k-2}\ell_{k,j}(u)D^j$ and cofactor expansion with respect to the top-right entry of a $k\times k$ determinant.

We can simplify the right-hand side of \eqref{eq:D1vOmega} with \eqref{eq:Kluyver_det}.
After this, we will  arrive at \eqref{eq:vOmega_int_repn} by computing  $ \lim_{u\to0^+}|\mathcal L_{k}(u)|^{k/2}\check {\mathsf{\Omega}}_k(u)$ with the Wro\'nskian factorization methods in \cite{Zhou2017BMdet}.
 Concretely speaking, when  $k=2n-1$ is odd, we have (cf.\ \cite[Propositions 4.4 and 5.6]{Zhou2017BMdet})\begin{align}\begin{split}
\lim_{u\to0^+}|\mathcal L_{k}(u)|^{k/2}\check {\mathsf{\Omega}}_k(u)={}&[(2n)!!]^{2n-1}(-1)^{\frac{(n-1)(n-2)}{2}}[\Gamma(n/2)]^{2}\frac{{\mathsf M}_{k-1}\check{\mathsf M}_{k-1}}{2^{(n-1)(2n-1)+2}}\\={}&\frac{[(k+1)!!]^{k}(-1)^{\left\lfloor \frac{k}{4} \right\rfloor}}{2^{\left\lfloor \frac{k}{2}\right\rfloor  \left(2 \left\lfloor \frac{k+1}{2}\right\rfloor -1\right)}}\frac{\left[\Gamma \big(\frac{k+1}{4}\big)\right]^2}{4} {\mathsf M}_{k-1}\check{\mathsf M}_{k-1};\end{split}
\end{align}  when $ k=2n$ is even, we have (cf.\ \cite[Propositions 4.7 and 5.10]{Zhou2017BMdet})
\begin{align}\begin{split}
\lim_{u\to0^+}|\mathcal L_{k}(u)|^{k/2}\check {\mathsf{\Omega}}_k(u)={}&[(2n+1)!!]^{2n}(-1)^{\frac{n(n-1)}{2}}\frac{{\mathsf M}_{k-1}\check{\mathsf M}_{k-1}}{2^{(2n-1)n}}\\={}&\frac{[(k+1)!!]^{k}(-1)^{\left\lfloor \frac{k}{4} \right\rfloor}}{2^{\left\lfloor \frac{k}{2}\right\rfloor  \left(2 \left\lfloor \frac{k+1}{2}\right\rfloor -1\right)}}{\mathsf M}_{k-1}\check{\mathsf M}_{k-1}.\end{split}
\end{align}As in \cite[\S\S4--5]{Zhou2017BMdet}, these factorizations of Wro\'nskian determinants draw on routine asymptotic analysis of the off-shell Bessel moments as well as  some elementary row and column manipulations of  $ \check {\mathsf{\Omega}}_k(u)$.

Meanwhile, when $k=2n-1$ is odd, we have (cf.\ \cite[Propositions 4.3 and 5.7]{Zhou2017BMdet})\begin{align}\begin{split}
\lim_{u\to1^-}|\mathcal L_{k}(u)|^{k/2}\check {\mathsf{\Omega}}_k(u)={}&\frac{|\mathcal L_{k}(1)|^{k/2}}{2^{(n-1)(2n-1)}}(-1)^\frac{(n-1)(n-2)}{2}\mathsf M_{k-2}\check{\mathsf M}_{k}\\={}&\frac{(k+2)^{k/2}(k!!)^{k}}{2^{k\left\lfloor\frac k2\right\rfloor}}(-1)^{\left\lfloor \frac{k}{4} \right\rfloor}\mathsf M_{k-2}\check{\mathsf M}_{k}\mathsf ;\end{split}
\end{align}when  $ k=2n$ is even, we have (cf.\ \cite[Propositions 4.6 and 5.11]{Zhou2017BMdet})
\begin{align}\begin{split}
\lim_{u\to1^-}|\mathcal L_{k}(u)|^{k/2}\check {\mathsf{\Omega}}_k(u)={}&(2n+2)^{n}\frac{[(2n)!!]^{2n}}{2^{n}}(-1)^{\frac{n(n-1)}{2}}\frac{(n-1)!}{2^{(2n-1)n          +1}}\mathsf M_{k-2}\check{\mathsf M}_{k}\\={}&\frac{(k+2)^{k/2}(k!!)^{k}}{2^{k\left\lfloor\frac k2\right\rfloor}}(-1)^{\left\lfloor \frac{k}{4} \right\rfloor}\frac{\big(\frac{k}{2}-1\big)!}{2} \mathsf M_{k-2}\check{\mathsf M}_{k} .\end{split}
\end{align}As in \cite[\S\S4--5]{Zhou2017BMdet}, these factorizations arise from  applications of the Wro\'nskian relation \begin{align}
\det\begin{pmatrix*}[r]I_{0}(t) & K_0(t) \\
\frac{\D}{\D t}I_{0}(t) & \frac{\D}{\D t}K_{0}(t) \\
\end{pmatrix*}=-\frac{1}{t}
\end{align}to individual entries of   $ \check {\mathsf{\Omega}}_k(u)$ in the on-shell limit. This proves \eqref{eq:vOmega_1}.

Integrating by parts, we obtain \cite[(5.51)]{Zhou2017BMdet}\begin{align}
\begin{split}&\int_0^u\frac{p_{n}\big(\sqrt{\upsilon}\big)}{\sqrt{\upsilon}}\log \upsilon\D \upsilon\equiv\int_0^u\left[\int_0^\infty J_0\big(\sqrt{\upsilon}t\big)[J_0(t)]^nt\D t\right]\log \upsilon\D \upsilon \ \\={}&2\big(\sqrt{u}\log u\big)\int_0^\infty J_1\big(\sqrt{u}t\big)[J_0(t)]^n\D t-4\int_0^\infty \frac{1-J_0\big(\sqrt{u}t\big)}{t}[J_0(t)]^n\D t. \end{split}\label{eq:Kluyver_log_int_part}
\end{align} Sending $u$ to $1$ in the equation above, before applying  \eqref{eq:m_relay} to \eqref{eq:vOmega_int_repn} and exploiting the well-established fact  $\check{\mathsf  M}_1=\IKM(0,3;1)=\frac{\pi}{\sqrt{3}}m(1+x_1+x_2)$
  \cite[(118)]{Broadhurst2016}, we see that $ \check{\mathsf M}_n$ times the right-hand side of \eqref{eq:VacDetMahler} is  equal to $ \mathsf{m}_n\colonequals m\big(1+\sum_{j=1}^{n+1}x_j\big)$ for every $ n\in\mathbb Z_{>0}$.
Furthermore, we point out that  $  \check{\mathsf M}_n $ [appearing as the denominator in the left-hand side of   \eqref{eq:VacDetMahler}] is always strictly positive. This is because the non-negativity of Kluyver's probability density function $ p_n(x)\geq0,x\in(0,1)$ entails the monotonicity of Mahler measures $ \mathsf{m}_{n-1}\geq \mathsf{m}_{n-2}$, in view of \eqref{eq:m_relay} and \eqref{eq:Kluyver_log_int_part}.
  \end{proof}
   \section{Modularity of $   L(f_{3,15},4)$\label{sec:arithV5}}\subsection{Modular parametrizations on Verrill's $K3$ pencil\label{subsec:XA3_mod}}As described in \S\ref{subsec:plan}, Mahler measures and Bessel moments on $ \mathcal V_5$ will be better understood after being set against a pencil of $K3$ surfaces $ \widetilde {\mathcal V}_5(u)$. In this subsection, we will revisit Verrill's study of the modularity in this $K3$ pencil.
\subsubsection{Group $ \varGamma_0(6)_{+3}$ and Bessel moments}
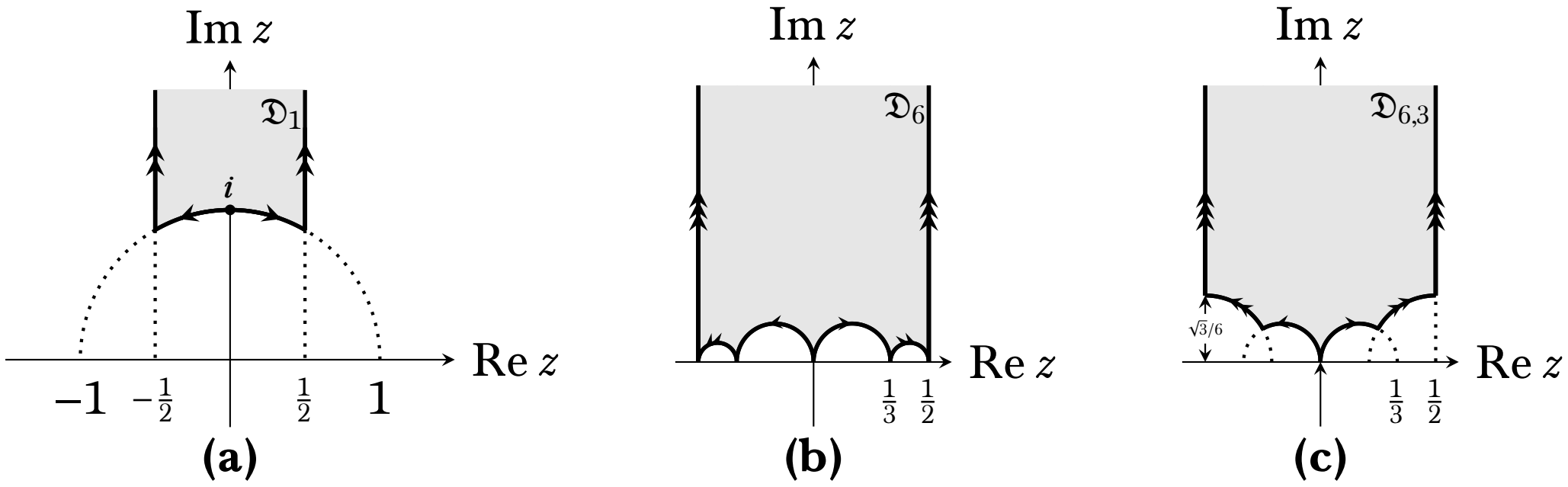
\begin{figure}[t]\begin{tikzpicture}[scale=1.3]

\draw[->](0,-.45)--(0,2)node[above]{$\I z$};
\draw[color=gray!20!white,fill] (.5,1.8)--(.5,{sqrt(3)/2})--plot[samples=120,domain=60:120] ({cos(\x)},{sin(\x)})--(-.5,{sqrt(3)/2})--(-.5,1.8)--(.5,1.8);

\draw[->](-1.5,0)--(1.5,0)node[right]{$\R z$};
\draw[dotted,thick](-0.5,{sqrt(3)/2})--(-0.5,0)node[below]{$^{-\frac12} $};
\draw[dotted,thick](0.5,{sqrt(3)/2})--(0.5,0)node[below]{$^{\frac12} $};
\draw[dotted, thick] plot[samples=180,domain=0:90] ({cos(\x)},{sin(\x)});

\draw[line width=1pt]  ({.5},{sqrt(3)/2})--(.5,1.55);
\draw[line width=1pt] plot[samples=60,domain=90:60] ({cos(\x)},{sin(\x)});

\draw[line width=1pt]  ({-.5},{sqrt(3)/2})--(-.5,1.55);
\draw[line width=1pt] plot[samples=60,domain=90:120] ({cos(\x)},{sin(\x)});

\draw[->,line width=1pt]  ({.5},{sqrt(3)/2})--(.5,1.45);
\draw[->,line width=1pt]  ({.5},{sqrt(3)/2})--(.5,1.35);
\draw[line width=1pt] (.5,1)--(0.5,1.8);
\draw[->,line width=1pt] plot[samples=40,domain=90:70] ({cos(\x)},{sin(\x)});
\draw[line width=1pt] plot[samples=60,domain=90:60] ({cos(\x)},{sin(\x)});

\draw[->,line width=1pt]  ({-.5},{sqrt(3)/2})--(-.5,1.45);
\draw[->,line width=1pt]  ({-.5},{sqrt(3)/2})--(-.5,1.35);
\draw[line width=1pt] (-.5,1)--(-0.5,1.8);
\draw[line width=1pt,->] plot[samples=40,domain=90:110] ({cos(\x)},{sin(\x)});
\draw[line width=1pt] plot[samples=60,domain=90:120] ({cos(\x)},{sin(\x)});

\draw[fill=black](0,1)circle[radius=0.03]node at (0,1.15){$_i$};
\draw[dotted, thick] plot[samples=120,domain=120:180] ({cos(\x)},{sin(\x)});
\draw(-1,-.03)node[below]{${-1} $};\draw(1,-.03)node[below]{${1} $};
\draw(0,-0.4) node[below]{\textbf{(a)}};
\node at (.35,1.6) {$^{ \mathfrak D_1}$};
\end{tikzpicture}\hspace{2em}\begin{tikzpicture}[scale=2]
\draw[->]({0},1.2)--({0},1.325)node[above]{$\I z$};
\draw (0,-.28)--(0,0);

\draw[color=gray!20!white,fill,ultra thin] (.5,1.2)--(.5,0)--plot[samples=360,domain=0:180] ({(5+cos(\x))/12},{sin(\x)/12})--({1/3},1.2);
\draw[color=gray!20!white,fill,ultra thin] ({1/3},1.2)--({1/3},0)--plot[samples=360,domain=0:180] ({0+1/6+cos(\x)/6},{sin(\x)/6})--(0,1.2);
\draw[color=gray!20!white,fill,ultra thin] (0,1.2)--(0,0)--plot[samples=360,domain=0:180] ({0-1/6+cos(\x)/6},{sin(\x)/6})--({-1/3},1.2);
\draw[color=gray!20!white,fill,ultra thin] ({-1/3},1.2)--({-1/3},0)--plot[samples=360,domain=0:180] ({(-5+cos(\x))/12},{sin(\x)/12})--(-.5,1.2);

\draw[->,line width=1pt] (.5,0)--(.5,.65);
\draw[->,line width=1pt] (-.5,0)--(-.5,.65);
\draw[->,line width=1pt] (.5,0)--(.5,.75);
\draw[->,line width=1pt] (-.5,0)--(-.5,.75);
\draw[->,line width=1pt] (.5,0)--(.5,.7);
\draw[->,line width=1pt] (-.5,0)--(-.5,.7);
\draw[line width=1pt] (.5,0)--(.5,1.2);
\draw[line width=1pt] (-.5,0)--(-.5,1.2);
\draw[->,line width=.5pt] plot[samples=20,domain=100:110] ({cos(\x)/12-5/12},{sin(\x)/12});
\draw[->,line width=.5pt] plot[samples=20,domain=120:130] ({cos(\x)/12-5/12},{sin(\x)/12});
\draw[->,line width=.5pt] plot[samples=20,domain=100:90] ({cos(\x)/12+5/12},{sin(\x)/12});
\draw[->,line width=.5pt] plot[samples=20,domain=80:70] ({cos(\x)/12+5/12},{sin(\x)/12});
\draw[line width=1pt] plot[samples=360,domain=0:180] ({cos(\x)/12-5/12},{sin(\x)/12});
\draw[line width=1pt] plot[samples=360,domain=0:180] ({cos(\x)/12+5/12},{sin(\x)/12});
\draw[->,line width=.5pt] plot[samples=20,domain=90:100] ({cos(\x)/6-1/6},{sin(\x)/6});
\draw[->,line width=.5pt] plot[samples=20,domain=100:90] ({cos(\x)/6+1/6},{sin(\x)/6});
\draw[line width=1pt] plot[samples=360,domain=0:180] ({cos(\x)/6-1/6},{sin(\x)/6});
\draw[line width=1pt] plot[samples=360,domain=0:180] ({cos(\x)/6+1/6},{sin(\x)/6});

\draw[line width=1pt] (.5,0)--(.5,1.2);
\draw[line width=1pt] (-.5,0)--(-.5,1.2);
\draw[line width=1pt] plot[samples=360,domain=0:180] ({cos(\x)/12-5/12},{sin(\x)/12});
\draw[line width=1pt] plot[samples=360,domain=0:180] ({cos(\x)/12+5/12},{sin(\x)/12});
\draw[line width=1pt] plot[samples=360,domain=0:180] ({cos(\x)/6-1/6},{sin(\x)/6});
\draw[line width=1pt] plot[samples=360,domain=0:180] ({cos(\x)/6+1/6},{sin(\x)/6});

\draw[->]({-0.6},0)--({+0.6},0)node[right]{$\R z$};

\draw(.5,0)node[below]{$^{\frac12} $};
\draw({1/3},0)node[below]{$^{\frac13} $};
\draw(0,-0.25) node[below]{\textbf{(b)}};
\node[color=black] at (0.4,1.075) {$^{ \mathfrak D_{6}}$};
\end{tikzpicture}\hspace{2em}\begin{tikzpicture}[scale=2]

\draw[->](0,-.28)--(0,0);

\draw[->](0,1.2)--(0,1.325)node[above]{$\I z$};

\draw[dotted,thick] (.5,1)--(.5,0);
\draw[color=gray!20!white,fill,ultra thin] (.5,1.2)--(.5,{.5/sqrt(3)})--plot[samples=360,domain=90:150] ({.5+.5/sqrt(3)*cos(\x)},{.5/sqrt(3)*sin(\x)})--(.25,1.2);
\draw[color=gray!20!white,fill,ultra thin] (.25,1.2)--(0.25,{sqrt(3)/12})--plot[samples=360,domain=60:180] ({0+1/6+cos(\x)/6},{sin(\x)/6})--(0,1.2);
\draw[color=gray!20!white,fill,ultra thin] (0,1.2)--(0,0)--plot[samples=360,domain=0:120] ({0-1/6+cos(\x)/6},{sin(\x)/6})--(-.25,1.2);
\draw[color=gray!20!white,fill,ultra thin] (-.25,1.2)--(-0.25,{sqrt(3)/12})--plot[samples=360,domain=30:90] ({-.5+.5/sqrt(3)*cos(\x)},{.5/sqrt(3)*sin(\x)})--({0-1/2},{.5/sqrt(3)})--(-.5,1.2);

\draw[->,line width=1pt] (.5,{.5/sqrt(3)})--(.5,.65);
\draw[->,line width=1pt] (-.5,{.5/sqrt(3)})--(-.5,.65);
\draw[->,line width=1pt] (.5,{.5/sqrt(3)})--(.5,.75);
\draw[->,line width=1pt] (-.5,{.5/sqrt(3)})--(-.5,.75);
\draw[->,line width=1pt] (.5,{.5/sqrt(3)})--(.5,.7);
\draw[->,line width=1pt] (-.5,{.5/sqrt(3)})--(-.5,.7);
\draw[line width=1pt] (.5,{.5/sqrt(3)})--(.5,1.2);
\draw[line width=1pt] (-.5,{.5/sqrt(3)})--(-.5,1.2);

\draw[->,line width=.5pt] plot[samples=20,domain=50:60] ({-.5+.5/sqrt(3)*cos(\x)},{.5/sqrt(3)*sin(\x)});
\draw[->,line width=.5pt] plot[samples=20,domain=60:70] ({-.5+.5/sqrt(3)*cos(\x)},{.5/sqrt(3)*sin(\x)});
\draw[->,line width=.5pt] plot[samples=20,domain=130:120] ({.5+.5/sqrt(3)*cos(\x)},{.5/sqrt(3)*sin(\x)});
\draw[->,line width=.5pt] plot[samples=20,domain=120:110] ({.5+.5/sqrt(3)*cos(\x)},{.5/sqrt(3)*sin(\x)});
\draw[line width=1pt] plot[samples=120,domain=90:150] ({.5+.5/sqrt(3)*cos(\x)},{.5/sqrt(3)*sin(\x)});
\draw[line width=1pt] plot[samples=120,domain=30:90] ({-.5+.5/sqrt(3)*cos(\x)},{.5/sqrt(3)*sin(\x)});
\draw[->,line width=.5pt] plot[samples=20,domain=90:100] ({cos(\x)/6-1/6},{sin(\x)/6});
\draw[->,line width=.5pt] plot[samples=20,domain=100:90] ({cos(\x)/6+1/6},{sin(\x)/6});
\draw[line width=1pt] plot[samples=240,domain=0:120] ({cos(\x)/6-1/6},{sin(\x)/6});
\draw[line width=1pt] plot[samples=240,domain=60:180] ({cos(\x)/6+1/6},{sin(\x)/6});

\draw[<-](-.5,{.5/sqrt(3)})--(-.5,{.5/sqrt(3)-.08});
\draw[<-](-.5,0)--(-.5,.08);
\node at (-.5,{.25/sqrt(3)}) {\fontsize{4}{4.8}\selectfont${\sqrt3/6}$};
\draw[->]({0-0.6},0)--({0+0.6},0)node[right]{$\R z$};

\draw[line width=1pt] (.5,{.5/sqrt(3)})--(.5,1.2);
\draw[line width=1pt] (-.5,{.5/sqrt(3)})--(-.5,1.2);

\draw[dotted,thick] plot[samples=180,domain=90:180] ({.5+.5/sqrt(3)*cos(\x)},{.5/sqrt(3)*sin(\x)});
\draw[dotted,thick] plot[samples=180,domain=0:90] ({-.5+.5/sqrt(3)*cos(\x)},{.5/sqrt(3)*sin(\x)});
\draw[dotted,thick] plot[samples=360,domain=0:180] ({cos(\x)/6-1/6},{sin(\x)/6});
\draw[dotted,thick] plot[samples=360,domain=0:180] ({cos(\x)/6+1/6},{sin(\x)/6});

\draw[line width=1pt] plot[samples=120,domain=90:150] ({.5+.5/sqrt(3)*cos(\x)},{.5/sqrt(3)*sin(\x)});
\draw[line width=1pt] plot[samples=120,domain=30:90] ({-.5+.5/sqrt(3)*cos(\x)},{.5/sqrt(3)*sin(\x)});
\draw[line width=1pt] plot[samples=240,domain=0:120] ({cos(\x)/6-1/6},{sin(\x)/6});
\draw[line width=1pt] plot[samples=240,domain=60:180] ({cos(\x)/6+1/6},{sin(\x)/6});

\draw(.5,0)node[below]{$^{\frac12} $};
\draw({1/3},0)node[below]{$^{\frac13} $};

\node[color=black] at (0.35,1.075) {$^{ \mathfrak D_{6,3}}$};
\draw(0,-0.25) node[below]{\textbf{(c)}};\end{tikzpicture}
\caption{(Adapted from   \cite[Fig.~2]{Zhou2018ExpoDESY}.) Fundamental domains for \textbf{a}~$ \varGamma_0(1)$, \textbf{b}~$ \varGamma_0(6)$, and  \textbf{c}~$ \varGamma_0(6)_{+3}$, where the boundary sides are identified along the \textit{arrows}.  Note that the boundaries of these fundamental domains consist of geodesic arcs (either vertical rays emanating from the $\R z$-axis or semi-circles centered on the $\R z$-axis) in the Poincar\'e upper half-plane.}\label{fig:fun_dom}\end{figure}

To derive modular representations of some off-shell  Bessel moments, we will need the Chan--Zudilin group governing the symmetries of certain  modular functions and modular forms. \begin{definition}[Chan--Zudilin group $ \varGamma_0(6)_{+3}$]\label{defn:CZgrp}Let  \begin{align}
\varGamma_0(N)\colonequals \left\{ \left.\begin{pmatrix}a & b \\
c & d \\
\end{pmatrix}\right|a,b,c,d\in\mathbb Z;ad-bc=1;c \equiv0\,(\!\bmod N)\right\}
\end{align}be the  Hecke congruence group of level $N\in\mathbb Z_{>0}$. The  Chan--Zudilin group $\varGamma_0(6)_{+3}=\langle\varGamma_0(6),\widehat W_3\rangle$  \cite[\S2]{ChanZudilin2010} are formed by adjoining the  involution   $ \widehat W_3\colonequals \frac{1}{\sqrt{3}}\left(\begin{smallmatrix}3&-2\\6&-3\end{smallmatrix}\right)$ to   $ \varGamma_0(6)$. This group enjoys a  modular function\begin{align}
X_{6,3}(z)\colonequals{}&\left[\frac{ \eta (2z ) \eta (6 z )}{\eta (z ) \eta (3z)}\right]^{6} \label{eq:X63_defn}
\intertext{and  a weight-2 modular form}
Z_{6,3}(z)\colonequals{}&\frac{[\eta(z)\eta(3z)]^{4}}{[\eta(2z)\eta(6z)]^{2}}\label{eq:Z63_defn}
\end{align}  for $z\in\mathfrak H\colonequals\{\tau\in\mathbb C|\I \tau>0\}$. The fundamental domain $  \mathfrak D_{6,3}$ of $ \varGamma_0(6)_{+3}$ is depicted in  Fig.~\ref{fig:fun_dom}\textit{c}. \end{definition}

\begin{remark}

The group $ \overline{\varGamma_0(6)_{+3}}=\varGamma_0(6)_{+3}/\{\widehat I,-\widehat I\}$ \big[where $ \widehat I=\left(\begin{smallmatrix}1&0\\0&1\end{smallmatrix}\right)$\big]  characterizes the monodromy for  Verrill's pencil of $K3$ surfaces  \cite[Theorem 2]{Verrill1996}:\footnote{Verrill's original notation for the pencil $\widetilde{\mathcal V}_5$ was  $ \mathscr X_{A_3}$, to acknowledge the fact that its root lattice is $ A_3$, with  Dynkin diagram $ \circ\!\!-\!\!\!-\!\!\circ\!\!-\!\!\!-\!\!\circ$.
}\begin{align}
\widetilde{\mathcal V}_5(u):(1+X+Y+Z)\left( 1+\frac{1}{X} +\frac{1}{Y}+\frac{1}{Z}\right)-u=0,
\end{align} whose Picard--Fuchs equation is the third-order Vanhove differential equation $ \widetilde L_3f(u)=0$ (cf.\ \cite[Theorem 1]{Verrill1996}).  Parametrizing $u$ with a suitable modular function, we can express solutions to this homogeneous differential equation as $ f(-64X_{6,3}(z))\in Z_{6,3}(z)(\mathbb C\oplus\mathbb C z\oplus\mathbb C z^2)$ (cf.\ \cite[Theorem 3]{Verrill1996}). Concretely speaking, we have the following  modular parametrizations for the off-shell Bessel moments \cite[Proposition 3.1]{Zhou2019BMdimQ}\begin{align}
\left\{ \begin{array}{@{}r@{\,=\,}l}F_{3,1}(u)&\frac{\pi^3}{40i}(2z-1)Z_{6,3}(z),\\[2pt]F_{3,2}(u)&\frac{\pi^{2}}{16}Z_{6,3}(z),\\[2pt]F_{3,3}(u)&\frac{\pi^{2}}{96}[1-3(2z-1)^{2}]Z_{6,3}(z),\end{array}\right.{}&
\label{eq:F3Z63}\end{align}
where $u=-64X_{6,3}(z)\in(0,4]$  corresponds to $ z=\frac{1}{2}+iy,y\geq\frac{1}{2\sqrt{3}}$. For the modular parametrization of off-shell sunrise $ F_{3,\SunRise}(u)$, see \S\ref{subsubsec:BKVsunrise}.\eor\end{remark}
\subsubsection{Automorphic functions and forms}
To facilitate further discussions of modular forms and related functions, we also need to recall some standard notations and terminologies.

\begin{definition}[Some function spaces]\label{defn:fnsp}We set  $ \widehat \gamma z\colonequals \frac{az+b}{cz+d}$ for $ \widehat \gamma=\left(\begin{smallmatrix}a&b\\c&d\end{smallmatrix}\right)$. For any well-defined function $ F:\mathfrak H\longrightarrow \mathbb C$ (without additional requirements on continuity, holomorphy etc.), we write $F[\widehat \gamma]_k:\mathfrak H\longrightarrow \mathbb C$ for the function $ (F[\widehat \gamma]_k)(z)=(cz+d)^{-k}F(\widehat \gamma z),z\in\mathfrak H$ for a given $\widehat\gamma=\left(\begin{smallmatrix}a&b\\c&d\end{smallmatrix}\right) $. We define the Dirichlet character   $ \chi_D(n)\colonequals\big(\frac D n\big)$ through the Jacobi--Kronecker symbol. Extending the conventions in \cite[Definition 1.2.3]{DiamondShurman}, we introduce the function spaces $ \mathscr M_k(\varGamma_0(N),\chi_D) $, $\mathscr M_k^w(\varGamma_0(N),\chi_D)$, $\mathscr S_k(\varGamma_0(N),\chi_D)$, $\mathscr A_k(\varGamma_0(N),\chi_D) $  as follows:\begin{itemize}
\item We refer to a function  $ f:\mathfrak H\longrightarrow \mathbb C$ as a modular (resp.\ weakly modular) form of weight $k\in\mathbb Z_{\geq0}$, level $N\in\mathbb Z_{>0}$ and multiplier $ \chi_D$, along with a corresponding notation $f(z)\in\mathscr M_k(\varGamma_0(N),\chi_D) $ [resp.\ $f(z)\in\mathscr M_k^{w}(\varGamma_0(N),\chi_D) $], if the function is holomorphic on $ \mathfrak H$, satisfies an invariance property $ f[\widehat \gamma]_k=\chi_D(d)f,\forall\widehat \gamma=\left(\begin{smallmatrix}a&b\\c&d\end{smallmatrix}\right) \in\varGamma_0(N)$, and $ (f[\widehat \alpha]_k)(z)$ admits a Taylor (resp.\ Laurent) expansion in $ q=e^{2\pi i z}$ for each $ \widehat \alpha\in\varGamma_0(1)$.
\item We  define the space of cusp forms (of weight $k$, level $N$ and multiplier $\chi_D$) as $ \mathscr S_k(\varGamma_0(N),\chi_D)=\mathscr M_k(\varGamma_0(N),\chi_D)\cap\{f:\mathfrak H\longrightarrow \mathbb C|\lim_{z\to i\infty}(f[\widehat \alpha]_k)(z)=0,\forall\widehat \alpha\in\varGamma_0(1)\}$.\item Without imposing the holomorphy constraint, we write\begin{align}
\mathscr A_k(\varGamma_0(N),\chi)\colonequals \left\{f:\mathfrak H\longrightarrow \mathbb C\left|f[\widehat \gamma]_k=\chi (d)f,\forall \widehat \gamma=\left(\begin{smallmatrix}a&b\\c&d\end{smallmatrix}\right)\in\varGamma_0(N)\right.\right\}
\end{align}for the space of automorphic forms of weight $k\in\mathbb Z$  and level $N\in\mathbb Z_{>0}$.  We further define\begin{align}
\mathscr A_k(\varGamma_0(6)_{+3},\pm)\colonequals
\mathscr A_k(\varGamma_0(6))\cap\{f:\mathfrak H\longrightarrow \mathbb C|f(\widehat W_3 z)=\pm3^{k/2} (1-2 z)^kf(z),\forall z\in\mathfrak H\}.
\end{align}
\end{itemize}When the Dirichlet character is trivial [\textit{i.e.}\ $\chi_1(d)\equiv1 $], we omit the multiplier in our notations for function spaces, resulting in $  \mathscr M_k(\varGamma_0(N))$, $\mathscr M_k^w(\varGamma_0(N)) $ etc.

\end{definition}\begin{remark}The cusp forms mentioned in the introduction satisfy $ f_{2,N}\in\mathscr S_2(\varGamma_0(N))$, $ f_{3,15}\in\mathscr S_3(\varGamma_0(15),\linebreak\chi_{-15})$, $ f_{4,6}\in\mathscr S_4(\varGamma_0(6))$ and $ f_{6,6}\in\mathscr S_6(\varGamma_0(6))$.\eor\end{remark}

With the information stated in Definitions \ref{defn:CZgrp}--\ref{defn:fnsp},  we have the following invariance properties for the Hauptmodul $ X_{6,3}(z)\in\mathscr A_0(\varGamma_0( 6)_{+3},+)\cap\mathscr M_0^w(\varGamma_0(6))$:\begin{align}
X_{6,3}(\widehat\gamma z)={}&X_{6,3}(z),& \forall z\in{}&\mathfrak H, \widehat \gamma\in\varGamma_0(6),\\X_{6,3}(\widehat W_3 z)={}&X_{6,3}(z),& \forall z\in{}&\mathfrak H.\label{eq:X63W3}\intertext{Meanwhile, the weight-2 modular form $ Z_{6,3}(z)\in\mathscr A_2(\varGamma_0( 6)_{+3},-)\cap\mathscr M_2^w(\varGamma_0(6))$ transforms  as follows:}
Z_{6,3}(\widehat\gamma z)={}&(cz+d)^{2}Z_{6,3}(z),& \forall z\in{}&\mathfrak H, \widehat \gamma=\left(\begin{smallmatrix}a&b\\c&d\end{smallmatrix}\right)\in\varGamma_0(6),\\Z_{6,3}(\widehat W_3 z)={}&-3 (2 z-1)^2Z_{6,3}(z),& \forall z\in{}&\mathfrak H.\label{eq:Z63W3}
\end{align} The modular form $ Z_{6,3}(z)$ is related to  $ X_{6,3}(z)$ and its derivative,  by  the following identity\begin{align}\left[
\frac{1}{2\pi i}\frac{\D X_{6,3}(z)}{\D z}\right]^2=[Z_{6,3}(z)X_{6,3}(z)]^{2}[1+4X_{6,3}(z)][1+16X_{6,3}(z)],\label{eq:X63'Z63}
\end{align}which can be deduced from \cite[(3.2.3) and (3.2.21)]{Zhou2017WEF}.

We may always verify identities like \eqref{eq:X63'Z63}   algorithmically, with finite amount of computations, thanks to the following well-known  arithmetic technique  that was reiterated by Chan--Zudilin  \cite[Remark 1]{ChanZudilin2010}.

\begin{lemma}[Uniqueness principle for Laurent expansions]\label{lm:CZ}Suppose that we have two weakly modular forms    $ A(z), B(z)\in \mathscr M_k^w(\varGamma_0(N))$.
If we  know that  the Laurent expansions    $ A(z)=\sum_{n=-M}^\infty a_{n}q^n$ and $ B(z)=\sum_{n=-M}^\infty b_{n}q^n$ (where $q=e^{2\pi i z}$) agree up to sufficiently many terms, that is, $ a_{n}=b_{n},\forall n\in\mathbb Z\cap[-M,\mu(k,M,N)]$ for a certain computable integer $ \mu(k,M,N)$, then $A(z)=B(z),\forall z\in\mathfrak H $.\end{lemma}
\begin{proof}Pick a suitable cusp form  $ f(z)\in\mathscr S_{k'}(\varGamma_0(N))\smallsetminus\{0\}$,\footnote{This is always possible for sufficiently large $k'$, since the equation $ \dim_{\mathbb C}\mathscr S_{k}(\varGamma_0(N))=0$ is satisfied by finitely many pairs of $(k,N)$ (see \cite[Lemma 5.1]{AGF_PartI} for even $k$ and \cite[Theorem 3.6.1]{DiamondShurman} for odd $k$).} such that both  $ A(z)[f(z)]^{M}$ and  $B(z)[f(z)]^{M}$ belong to $\mathscr M_{k+Mk'}(\varGamma_0(N))$. Since $ \dim_{\mathbb C}\mathscr M_{k+Mk'}(\varGamma_0(N))$ is finite, while the Taylor expansions for $ A(z)[f(z)]^{M}$ and $B(z)[f(z)]^{M}$ agree up to sufficiently many terms [say, more than  $\dim_{\mathbb C}\mathscr M_{k+Mk'}(\varGamma_0(N)) $], we must have $ A(z)=B(z)$. \end{proof}
 Aside from explicit bivariate polynomials in the ring $ \mathbb Z[X_{6,3}(z), Z_{6,3}(z)]$, we will also encounter, later in this article,  other automorphic objects on  $\varGamma_0(6)_{+3} $, as discussed in the proposition below. \begin{proposition}[Induced automorphic forms on $ \varGamma_0(6)_{+3}$]\label{prop:induced_Hecke6+3}Let $ k\in2\mathbb Z$ be a fixed even integer. \begin{enumerate}[leftmargin=*,  label=\emph{(\alph*)},ref=(\alph*),
widest=a, align=left]\item For any  $f_k(z)\in\mathscr A_k(\varGamma_0(1))$, define   $ F_k^{\pm}(z)\colonequals f_k(z)\pm3^{k/2}f_k(3z)$, then  \begin{align}F_k^{\pm}(z)\in \mathscr A_k(\varGamma_0(6)_{+3},\pm)\quad \text{and}\quad F_k^{\pm}(2z)\in
\mathscr A_k(\varGamma_0(6)_{+3},\pm).\end{align} \item\label{itm:Hecke6bisec} If  $g_k^{\pm}(z)\in
\mathscr A_k(\varGamma_0(6)_{+3},\pm)$, then    \begin{align}g_k^{\pm}\left( \frac{z}{2} \right)+g_k^{\pm}\left( \frac{z+1}{2} \right)\in
\mathscr A_k(\varGamma_0(6)_{+3},\pm)\quad\text{and} \quad   g_k^{\pm}\left( \frac{z}{2} \right)g_k^{\pm}\left( \frac{z+1}{2} \right)\in
\mathscr A_{2k}(\varGamma_0(6)_{+3},+).\end{align} \end{enumerate}\end{proposition}\begin{proof} \begin{enumerate}[leftmargin=*,  label={(\alph*)},ref=(\alph*),
widest=a, align=left]\item \label{itm:Hecke6_inv} For each $N\in\mathbb Z_{>0} $, it is straightforward to verify $ f_k(N\widehat \gamma z)=(cz+d)^kf_k(Nz),\forall z\in \mathfrak H,\widehat\gamma=\left(\begin{smallmatrix}a&b\\c&d\end{smallmatrix}\right)\in\varGamma_0(N)$. Meanwhile, since $ \varGamma_0(N)\supseteq \varGamma_0(6)$ for $N\in\{1,2,3,6\}$, we see immediately that  \begin{align}
F_k^{\pm}(\widehat\gamma z)={}&(cz+d)^{k}F_k^{\pm}(z),\label{eq:F_k_T}\\
F_k^{\pm}(2\widehat \gamma z)={}&(cz+d)^{k}F_k^{\pm}(2z),\label{eq:F_k_T'}\end{align}
 for all $ \widehat\gamma=\left(\begin{smallmatrix}a&b\\c&d\end{smallmatrix}\right)\in\varGamma_0(6)$.
This proves that   $F_k^{\pm}(z)\in
\mathscr A_k(\varGamma_0(6))$ and $ F_k^{\pm}(2z)\in
\mathscr A_k(\varGamma_0(6))$.

With the computations {\allowdisplaybreaks\begin{align}
(-\widehat W_3z)^{k}f_{k}(\widehat W_3z)={}&f_{k}\left( -\frac{1}{\widehat W_3z} \right)=f_{k}\left( \frac{-2(3z)+3}{(3z)-2} \right)=(3z-2)^{k}f_{k}(3z),\\(-2\widehat W_3z)^{k}f_{k}(2\widehat W_3z)={}&f_{k}\left( -\frac{1}{2\widehat W_3z} \right)=f_{k}\left( \frac{-(6z)+3}{(6z)-4} \right)=2^{k}(3z-2)^{k}f_{k}(6z),\\(-3\widehat W_3z)^{k}f_{k}(3\widehat W_3z)={}&f_{k}\left( -\frac{1}{3\widehat W_3z} \right)=f_{k}\left( \frac{-2z+1}{3z-2} \right)=(3z-2)^{k}f_{k}(z),\\(-6\widehat W_3z)^{k}f_{k}(6\widehat W_3z)={}&f_{k}\left( -\frac{1}{6\widehat W_3z} \right)=f_{k}\left( \frac{-(2z)+1}{3(2z)-4} \right)=2^{k}(3z-2)^{k}f_{k}(2z),
\end{align}}we can  check that \begin{align}F_k^{\pm}(\widehat W_3 z)={}&\pm3^{k/2} (1-2 z)^kF_k^{\pm}(z),\label{eq:F_k_W}\\F_k^{\pm}(2\widehat W_3 z)={}&\pm3^{k/2} (1-2 z)^kF_k^{\pm}(2z)\label{eq:F_k_W'}
\end{align}   hold true. Therefore, we indeed have   $F_k^{\pm}(z)\in
\mathscr A_k(\varGamma_0(6)_{+3},\pm)$ and $ F_k^{\pm}(2z)\in
\mathscr A_k(\varGamma_0(6)_{+3},\pm)$.\item
To verify\begin{align}
g_k^{\pm}\left( \frac{\widehat \gamma z}{2} \right)+g_k^{\pm}\left( \frac{\widehat \gamma z+1}{2} \right)={}&(cz+d)^{k}\left[ g_k^{\pm}\left(  \frac{z}{2} \right)+g_k^{\pm}\left( \frac{z+1}{2} \right) \right]\label{eq:F_k_T''}
\end{align} for all $ \widehat\gamma=\left(\begin{smallmatrix}a&b\\c&d\end{smallmatrix}\right)\in\varGamma_0(6)$, it suffices to check it against  the generators of the Hecke congruence subgroup $ \varGamma_0(6)$, which are   $ \left(\begin{smallmatrix}1&1\\0&1\end{smallmatrix}\right)$, $ \left(\begin{smallmatrix}5&-1\\6&-1\end{smallmatrix}\right)$,  $ \left(\begin{smallmatrix}7&-3\\12&-5\end{smallmatrix}\right)$, and  $ \left(\begin{smallmatrix}-1&0\\0&-1\end{smallmatrix}\right)$, according to the Farey--Kulkarni algorithm \cite{Kulkarni}.  Noting that $ \frac12\left(\begin{smallmatrix}5&-1\\6&-1\end{smallmatrix}\right)z=\left(\begin{smallmatrix}5&-3\\12&-7\end{smallmatrix}\right)\frac{z+1}{2}\in\varGamma_0(6)\frac{z+1}{2}$, we have \begin{align}
g_k^{\pm}\left(\frac {\left(\begin{smallmatrix}5&-1\\6&-1\end{smallmatrix}\right)z}2 \right)=[6(z+1)-7]^{k}g_k^{\pm}\left(\frac{z+1}{2} \right)=(6z-1)^kg_k^{\pm}\left(\frac{z+1}{2} \right).\label{eq:f_k_half}
\end{align}Similarly, by  $ \frac12\left(\begin{smallmatrix}5&-1\\6&-1\end{smallmatrix}\right)z+\frac{1}{2}=\left(\begin{smallmatrix}11&-1\\12&-1\end{smallmatrix}\right)\frac{z}{2}\in\varGamma_0(6)\frac{z}{2}$, we obtain $ g_k^{\pm}\left( \frac12\left(\begin{smallmatrix}5&-1\\6&-1\end{smallmatrix}\right)z+\frac{1}{2} \right)=(6z-1)^kg_k^{\pm}\left(\frac{z}{2} \right)$. Working along this line of thought, one can  confirm  \eqref{eq:F_k_T''} when  $ \widehat \gamma$ is any one of the generators for $ \varGamma_0(6)$. Therefore,  $ g_k^{\pm}\left(  \frac{z}{2} \right)+g_k^{\pm}\big( \frac{z+1}{2} \big)\in\mathscr A_k(\varGamma_0(6))$.

 To further demonstrate that   $ g_k^{\pm}\left(  \frac{z}{2} \right)+g_k^{\pm}\big( \frac{z+1}{2} \big)\in\mathscr A_k(\varGamma_0(6),\pm)$, we need $ \widehat W_3\left(\begin{smallmatrix}5&-1\\6&-1\end{smallmatrix}\right)\frac{\widehat W_3z}2=\frac{z}{2}$, which entails\begin{align}
g_k^{\pm}\left(  \frac{z}{2} \right)=\frac{\pm3^{k/2}}{[3(z-1)]^{k}}g_k^{\pm}\left(  \frac{5\frac{\widehat W_3z}{2}-1} {6\frac{\widehat W_3z}{2}-1}\right)=\frac{\pm3^{k/2}}{[3(2z-1)]^{k}}g_k^{\pm}\left( \frac{\widehat W_3z}2 \right),
\end{align}  as well as $ \frac{\widehat W_3z+1}2=\widehat W_3\left(\begin{smallmatrix}1&-1\\6&-5\end{smallmatrix}\right)\frac{z+1}{2}$, which leads to\begin{align}
g_k^{\pm}\left(  \frac{\widehat W_3z+1}2 \right)=\frac{\pm3^{k/2}(2z-1)^k}{(3z-2)^{k}}g_k^{\pm}\left(  \frac{\frac{z+1}{2}-1} {6\frac{z+1}{2}-5}\right)=\pm3^{k/2}(2z-1)^kg_k^{\pm}\left( \frac{z+1}{2} \right).
\end{align}

The proof of    $ g_k^{\pm}\left(  \frac{z}{2} \right)g_k^{\pm}\big( \frac{z+1}{2} \big)\in\mathscr A_{2k}(\varGamma_0(6),+)$ is essentially similar.
 \qedhere\end{enumerate}
\end{proof}\begin{corollary}[Sum rules of certain modular functions and modular forms] Set   \begin{align} \mathscr F_4(\tau)\colonequals E_{4}(\tau) -E_{4}(2\tau) - 9 E_{4}(3\tau) + 9 E_{4}(6\tau),\end{align} where  \begin{align} E_4(z)\colonequals \frac{45}{\pi^{4}}\sum_{\substack{m,n\in \mathbb Z\\m^2+n^2\neq0}}\frac{1}{(m+nz)^{4}}=1+240\sum_{n=1}^\infty \frac{n^3e^{2\pi inz}}{1-e^{2\pi i nz}}\in\mathscr M_4(\varGamma_0(1))\label{eq:E4_defn}\end{align} is the holomorphic Eisenstein series of weight $4$. We have
\begin{align}
\frac{Z_{6,3}(z)}{2\pi i}\frac{\D X_{6,3}(z)}{\D z}=\frac{\mathscr F_4(z)}{240},\label{eq:Z63X63'_E4_form}
\end{align}and this modular form of weight $4$ satisfies \begin{align}
2^{4}\mathscr F_4(z)=\mathscr F_4\left( \frac{z}{2} \right)+\mathscr F_4\left( \frac{z+1}{2} \right),\label{eq:F4sum}
\end{align}for all $ z\in\mathfrak H$. Moreover, the following sum rules hold for all $ z\in\mathfrak H$: \begin{align}
X_{6,3}\left( \frac{z}{2} \right)+X_{6,3}\left( \frac{z+1}{2} \right)={}&4X_{6,3}(z)[3+16X_{6,3}(z)],\label{eq:X63_sum_mod}\\X_{6,3}\left( \frac{z}{2} \right)X_{6,3}\left( \frac{z+1}{2} \right)={}&-X_{6,3}(z),\label{eq:X63_prod_mod}
\\Z_{6,3}\left( \frac{z}{2} \right)+Z_{6,3}\left( \frac{z+1}{2} \right)={}&2Z_{6,3}(z)[1+8X_{6,3}(z)],\label{eq:Z63_sum_mod}\\Z_{6,3}\left( \frac{z}{2} \right)Z_{6,3}\left( \frac{z+1}{2} \right)={}&[Z_{6,3}(z)]^2.\label{eq:Z63_prod_mod}
\end{align} \end{corollary}\begin{proof}From Proposition \ref{prop:induced_Hecke6+3}\ref{itm:Hecke6_inv}, we know that $ \mathscr F_4(z)\in\mathscr A_4(\varGamma_0(6)_{+3},-)\cap\mathscr M_4^{w}(\varGamma_0(6))$ is a  weakly modular form of weight $4$ and level $6$. We can subsequently verify \eqref{eq:Z63X63'_E4_form} by invoking the arithmetic technique in Lemma \ref{lm:CZ}. The remaining sum rules \eqref{eq:F4sum}--\eqref{eq:Z63_prod_mod} can be checked in a similar manner, by virtue of Proposition \ref{prop:induced_Hecke6+3}\ref{itm:Hecke6bisec}.
\end{proof}\subsection{$ L(f_{3,15},4)$ as lattice sums and Eichler integrals\label{subsec:Lf315Eichler}}The main purpose of this subsection is to represent $ L(f_{3,15},4)$ as an integral over a modular form of weight $6$ and level $6$.
\subsubsection{Lattice sums and their functional relations\label{subsubsec:latticeCCL}}
To begin, we will represent the special $ L$-value $ L(f_{3,15},4)$ by  lattice sums. Our derivations are inspired by  previous developments of Chan--Cooper--Liaw \cite[]{ChanCooperLiaw2008} and Gross--Zagier \cite{GrossZagierI}. \begin{proposition}[$ L$-value as lattice sums]We have the following identity:\begin{align}\begin{split}
L(f_{3,15},4)\colonequals {}&\frac{8\pi^{4}}{3}\int_0^{i\infty}f_{3,15}(z)z^3\D z\\={}&\frac{1}{2}\sum_{\substack{m,n\in\mathbb Z\\m^2+n^{2}\neq0}}\frac{1}{\left\vert m+n \frac{1+i\sqrt{15}}{2} \right\vert^4\left(m+n \frac{1-i\sqrt{15}}{2}\right)^2}\\{}&-\frac{1}{54}\sum_{\substack{m,n\in\mathbb Z\\m^2+n^{2}\neq0}}\frac{1}{\left\vert m+n \frac{3+i\sqrt{15}}{6} \right\vert^4\left(m+n \frac{3-i\sqrt{15}}{6}\right)^2}\end{split}.\label{eq:CCL}
\end{align}\end{proposition}
\begin{proof}We recall from the work of Chan--Cooper--Liaw \cite[(4.2) and (4.4)]{ChanCooperLiaw2008} the following lattice sums:\begin{align}
[\eta(3z)\eta(5z)]^3={}&\frac{1}{2}\sum_{m,n\in\mathbb Z}\left(m+n \frac{1+i\sqrt{15}}{2}\right)^2e^{2\pi i(m^{2}+mn+4n^{2})z},\label{eq:eta3eta5}\\{[}\eta(z)\eta(15z)]^3={}&-\frac{3}{2}\sum_{m,n\in\mathbb Z}\left(m+n \frac{3+i\sqrt{15}}{6}\right)^2e^{2\pi i(3m^{2}+3mn+2n^{2})z}.\label{eq:eta1eta15}
\end{align} With these  series representations  in hand, we  integrate   the product of  $ f_{3,15}(z)=[\eta(3z)\eta(5z)]^3+[\eta(z)\eta(15z)]^3$ and $z^3$ over the positive $\I z$-axis to arrive at \eqref{eq:CCL}.  \end{proof}\begin{remark}This is essentially the method of Rogers--Wan--Zucker \cite{RogersWanZucker2015} and Li--Long--Tu \cite{LiLongTu2018}, who also studied many cases of $ L(f,s)$ where $f\neq f_{3,15}$.\eor\end{remark}

Since $ L(f_{3,15},4)$ is real-valued, we can exploit a complex conjugation to  rewrite  \eqref{eq:CCL} as\begin{align}L(f_{3,15},4)={}&
\frac{1}{2}\sum_{\substack{m',n\in\mathbb Z\\m'^2+n^{2}\neq0}}\frac{1}{\left\vert m'+3n \tau_{*} \right\vert^4\left(m'+3n \tau_{*}\right)^2}-\frac{1}{54}\sum_{\substack{m,n\in\mathbb Z\\m^2+n^{2}\neq0}}\frac{1}{\left\vert m+n  \tau_{*} \right\vert^4\left(m+n  \tau_{*}\right)^2}\label{eq:CCL'}\tag{\ref{eq:CCL}$'$}
\end{align} for  $ \tau_*\colonequals\frac{1}{2} +\frac{i\sqrt{5}}{2\sqrt{3}}$.
Here, we have used $ m'=m-1$ in \eqref{eq:CCL'} to match the first lattice sum on the right-hand side of    \eqref{eq:CCL}. For arbitrary $ z\in\mathfrak H$ and $ \R s>0$, Gross--Zagier \cite[p.~296]{GrossZagierI} considered the following non-holomorphic Eisenstein series of weight 2:\begin{align}
E_{2,s}(z)\colonequals \frac{1}{2}\sum_{\substack{m,n\in\mathbb Z\\\gcd(m,n)=1}}\frac{(\I z)^s}{|m+nz|^{2s}(m+nz)^2}=\frac{1}{2\zeta(2s+2)}\sum_{\substack{m,n\in\mathbb Z\\m^2+n^{2}\neq0}}\frac{(\I z)^s}{|m+nz|^{2s}(m+n z)^2},
\end{align}where $\zeta(2s+2)\colonequals \sum_{n=1}^\infty n^{-2s-2} $. Using the notation of Gross--Zagier, we may  reformulate \eqref{eq:CCL'} as\begin{align}L(f_{3,15},4)=
\frac{4 \pi ^6}{42525}\left[ 3E_{2,2 }(3\tau_*)-E_{2,2 }(\tau_*)\right].\label{eq:CCL''}\tag{\ref{eq:CCL}$''$}
\end{align}Writing $ \I z=\frac{z-\overline z}{2i}$, $ |m+nz|^2=(m+nz)(m+n\overline z)$, and regarding $ z,\overline z$ as two independent variables under partial differentiations, one can verify that (cf.\ \cite[pp.~298--299]{GrossZagierI})\begin{align}
\frac{(\I z)^s}{|m+nz|^{2s}(m+nz)^2}=\frac{2i}{s+1}\frac{\partial}{\partial z}\frac{(\I z)^{s+1}}{|m+n z|^{2s+2}}
\end{align}and\begin{align}
E_{2,s }(z)=\frac{2i}{s+1}\frac{\partial}{\partial z} E(z,s+1),\label{eq:E22_via_EZF}
\end{align}where  (cf.~\cite[p.~207]{GrossZagier1985} and \cite[(1.4)]{EZF})\begin{align}
E(z,s)\colonequals \frac{1}{2}\sum_{\substack{m,n\in\mathbb Z\\\gcd(m,n)=1}}\frac{(\I z)^s}{|m+nz|^{2s}}=\frac{1}{2\zeta(2s)}\sum_{\substack{m,n\in\mathbb Z\\m^2+n^2\neq0}}\frac{(\I z)^s}{|mz+n|^{2s}}
\end{align}is the Epstein zeta function (also known as ``real-analytic Eisenstein series''), satisfying $E(\widehat \gamma z,s)=E(z,s)$, $\forall z\in\mathfrak H, \widehat \gamma\in\varGamma_0(1) $. Therefore, we will momentarily shift our focus to a combination of lattice sums  \begin{align} \mathfrak L_{s}(z)\colonequals {}&E(z,s)-E(3z,s),\end{align} which transforms like $ F_0(z)$ in Proposition  \ref{prop:induced_Hecke6+3}.
\begin{proposition}[A sum rule for lattice sums]For $ z=\frac{1}{2}+iy,y>0$ and  $ \R s>1$,  we have a sum rule \begin{align}
\left(2^s+\frac{1}{2^{s-1}}\right)\mathfrak L_{s}(z)={}&2\mathfrak L_{s}\left( \frac{z}{2} \right)+\mathfrak L_{s}(2z).\label{eq:LS_sum}
\end{align}In particular, for   $ \tau_*=\frac{1}{2} +\frac{i\sqrt{5}}{2\sqrt{3}}$, we have\begin{align}
\mathfrak L_{s}(\tau_*)={}& -\mathfrak L_{s}\left( \frac{\tau_*}{2} \right)=\frac{\mathfrak L_{s}(2\tau_*)}{2^s+\frac{1}{2^{s-1}}+2},\label{eq:LS_sum_spec}\\\begin{split} E_{2,s}(\tau_*)-3E_{2,s}(3\tau_*)={}&\frac{E_{2,s}\big(\frac{\tau_*}{2}\big)-3E_{2,s}\big(\frac{3\tau_*}{2}\big)+E_{2,s}\big(\frac{\tau_*-1}{2}\big)-3E_{2,s}\big(\frac{3(\tau_*-1)}{2}\big)}{2}\\={}&\frac{E_{2,s}(2\tau_*)-3E_{2,s}(6\tau_*)}{2^s+\frac{1}{2^{s+1}}-\frac{1}{4}}.\end{split}\label{eq:GZ_sum_spec}\end{align}\end{proposition}\begin{proof}
Let $ \mathfrak L_s^\pm (z,s)\colonequals E(z,s)\pm E(3z,s)$, then we can verify\begin{align}
\left( \frac{1}{2^{s-1}} +2^{s}\right)\mathfrak L_s^\pm(z,s)-{}&\mathfrak L_s^\pm\left(\frac{z}{2},s\right)-\mathfrak L_s^\pm\left(\frac{z+1}{2},s\right)-\mathfrak L_s^\pm(2z,s)=0
\end{align} by showing that the left-hand side of the equation above  belongs to $ \mathscr A_0(\varGamma_0(6)_{+3},\pm)$, resides in the kernel space of the Helmholtz operator $ \Delta ^{\mathfrak H}_z-s(s-1)=(\I z)^{2}\left[ \frac{\partial^2}{\partial (\R z)^2} +\frac{\partial^2}{\partial (\I z)^2}\right]-s(s-1)$, and tends to zero as $z$ approaches  any cusp  of $ \varGamma_0(6)$ (cf.\ \cite[Lemma 2.1]{EZF}). When $ z=\frac{1}{2}+iy,y>0$  happens, we have $\mathfrak L_s^\pm \big(\frac{z}{2},s\big)=\mathfrak L_s^\pm \big(\frac{z+1}{2},s\big)$, hence the sum rule stated in  \eqref{eq:LS_sum}.

Noting that the evaluations $  \frac{\tau_*}{2} =\frac{1}{4} +\frac{i\sqrt{5}}{4\sqrt{3}}$ and $- \frac{1}{3\tau_{*}}=-\frac{1}{4} +\frac{i\sqrt{5}}{4\sqrt{3}} $  bring us
\begin{align} \mathfrak L_{s}\left( \frac{\tau_*}{2} \right)=\mathfrak L_{s}\left(- \frac{1}{3\tau_{*}} \right)=E\left(- \frac{1}{3\tau_{*}} ,s\right)-E\left(- \frac{1}{\tau_{*}} ,s\right)=E(3\tau_*,s)-E(\tau_*,s)=-\mathfrak L_{s}(\tau_{*}),\end{align}
we can deduce \eqref{eq:LS_sum_spec} from \eqref{eq:LS_sum}.

To verify \eqref{eq:GZ_sum_spec}, one differentiates both sides of   \eqref{eq:LS_sum} in $y$, before specializing to  $ y=\frac{\sqrt{5}}{2\sqrt{3}}$, and manipulating the  lattice sums by modular transformations. We leave the details to our readers.  \end{proof}

\subsubsection{From lattice sums to  Eichler integrals\label{subsubsec:latticeEichler}}

Let \begin{align}
E_6(z)\colonequals \frac{945}{2\pi^{6}}\sum_{\substack{m,n\in \mathbb Z\\m^2+n^2\neq0}}\frac{1}{(m+nz)^{6}}=1-504\sum_{n=1}^\infty\frac{n^5e^{2\pi inz}}{1-e^{2\pi inz}}
\end{align}be the holomorphic Eisenstein series of weight $6$. In what follows, we will frequently use the following function\begin{align}
\mathscr F_6(\tau)\colonequals E_6(\tau )-E_6(2\tau )-27E_6(3 \tau )+27E_6(6 \tau ),\quad \tau\in\mathfrak H.\label{eq:F_tau_defn}
\end{align}\begin{proposition}[Eichler integrals  for lattice sums]\label{prop:Eichler_f315}\begin{enumerate}[leftmargin=*,  label=\emph{(\alph*)},ref=\emph{(\alph*)},
widest=a, align=left]\item For $ z=\frac{1}{2}+iy,y>0$, we have{\allowdisplaybreaks\begin{align}\begin{split}&E(6z,3)-E(2z,3)-8[E(3z,3)-E(z,3)]\\={}&\frac{9765 \zeta (5)}{4 \pi ^5 y^2}+15i \int_{\frac{1}{2}+iy}^{i\infty}\mathscr F_6(\tau)\frac{\big(\tau-\frac{1}{2}-iy\big)^{2}\big(\tau-\frac{1}{2}+iy\big)^2}{y^2}\D\tau,\end{split}\label{eq:EZF_diff_repn}\\\begin{split}&
3E_{2,2 }(6z)-E_{2,2 }(2z)-4[3E_{2,2 }(3z)-E_{2,2 }(z)]\\={}&-\frac{3255 \zeta (5)}{4 \pi ^5 y^3}+\frac{5i}{16} \int_{\frac{1}{2}+iy}^{i\infty}\mathscr F_6(\tau)\frac{16y^4-(2\tau-1 )^4}{y^{3}}\D\tau,\label{eq:L_KZ}\end{split}
\end{align}}where  $\zeta(5)=\sum_{n=1}^\infty n^{-5} $. \item We have a vanishing identity:\begin{align}
\frac{651 \zeta (5)}{4 \pi ^5 }+i \int_{\frac{1}{2}}^{i\infty}\mathscr F_6(\tau)\left(\tau-\frac{1}{2}\right)^{4}\D\tau=0.\label{eq:Fint_9765}
\end{align} \item For $ z=\frac{1}{2}+iy,y>0$, we have\begin{align}
\begin{split}&3E_{2,2 }(6z)-E_{2,2 }(2z)-4[3E_{2,2 }(3z)-E_{2,2 }(z)]\\={}&5iy \int_{\frac{1}{2}+iy}^{i\infty}\mathscr F_6(\tau)\D\tau+\frac{5i}{144y^{3}} \int_{\frac{1}{2}+\frac{i}{12y}}^{i\infty}\mathscr F_6(\tau)\D\tau.\end{split}\label{eq:EGZ_sum_symm}
\end{align}In particular, for $ \tau_*=\frac{1}{2}+\frac{i\sqrt{5}}{2\sqrt{3}}$ and $ \widehat W_3\tau_*=\frac{1}{2}+\frac{i}{2\sqrt{15}}$, the following formula holds:\begin{align}
6\left( \frac{\sqrt{15}}{2\pi} \right)^{5}L(f_{3,15},4)={}&\frac{\pi}{63i}\left[ \int_{\widehat W_3\tau_*}^{i\infty}\mathscr F_6(z)\D z+25 \int_{\tau_*}^{i\infty}\mathscr F_6(z)\D z \right].\label{eq:L4_Eichler}
\end{align} \end{enumerate}\end{proposition}\begin{proof} \begin{enumerate}[leftmargin=*,  label={(\alph*)},ref=\emph{(\alph*)},
widest=a, align=left]\item We start by considering an Epstein zeta function\begin{align}
E(z,3)\colonequals \frac{1}{2}\sum_{\substack{m,n\in\mathbb Z\\\gcd(m,n)=1}}\frac{(\I z)^{3}}{|m+nz|^{6}}=\frac{945}{2\pi^{6}}\sum_{\substack{m,n\in\mathbb Z\\m^2+n^{2}\neq0}}\frac{(\I z)^{3}}{|m+nz|^{6}}.
\end{align}
From \cite[(1.8) and a variation on (4.9a)]{EZF}, we obtain the following integral representation  for all $ z\in\mathfrak H$: \begin{align}
E(z,3)=(\I z)^3+\frac{2835 \zeta (5)}{8 \pi ^5 (\I z)^2}-\frac{15}{8}\R\int_z^{i\infty}[1-E_6(\tau)]\frac{i(\tau-z)^{2}(\tau-\overline z)^2}{(\I z)^2}\D\tau.\label{eq:EpsEz3}
\end{align} This is a generalization of  usual Eichler integrals such as $ \int_z^{i\infty}[1-E_6( \tau)](z-\tau)^{4}\D \tau$, in the spirit of Kontsevich--Zagier \cite{KontsevichZagier,AGF_PartI,AGF_PartII}.

Assuming that  $ z=\frac{1}{2}+iy$ for $y>0$, we reduce  \eqref{eq:EpsEz3}  to \begin{align}
E\left(\frac{1}{2}+iy,3\right)=y^3+\frac{2835 \zeta (5)}{8 \pi ^5 y^2}-\frac{15}{8}\int_{\frac{1}{2}+iy}^{i\infty}[1-E_6(\tau)]\frac{i\big(\tau-\frac{1}{2}-iy\big)^{2}\big(\tau-\frac{1}{2}+iy\big)^2}{y^2}\D\tau,\label{eq:EpsEz3'}\tag{\ref{eq:EpsEz3}$'$}
\end{align}
because the   last integral has a vanishing imaginary part. For  $n\in\{2,3,6\}$, one can readily generalize the formula above into\begin{align}
E\left(\frac{n}{2}+iny,3\right)=(ny)^3+\frac{2835 \zeta (5)}{8 \pi ^5(n y)^2}-\frac{15n^{3}}{8}\int_{\frac{1}{2}+iy}^{i\infty}[1-E_6(n\tau)]\frac{i\big(\tau-\frac{1}{2}-iy\big)^{2}\big(\tau-\frac{1}{2}+iy\big)^2}{y^2}\D\tau.
\end{align}One can thus verify \eqref{eq:EZF_diff_repn} by a linear combination of four integral representations.

Differentiating \eqref{eq:EpsEz3'} with respect to $y$, while noting that \begin{align}\begin{split}&
\frac{\partial}{\partial y}\frac{2y^3}{|m+nz|^{6}}=\frac{\partial}{\partial y}\left[\frac{y^3}{|m+nz|^{6}}+\frac{y^3}{|(m+n)-nz|^{6}}\right]\\={}&\frac{3y^2}{|m+nz|^{4}(m+nz)^2}+\frac{3y^2}{|(m+n)-nz|^{4}[(m+n)-nz]^2}
\end{split}\end{align} holds for $ z=\frac{1}{2}+iy$, we can verify that \begin{align}
E_{2,2 }\left( \frac{1}{2}+iy \right)=y^2-\frac{945 \zeta (5)}{4 \pi ^5 y^3}-\frac{5i}{64}\int_{\frac{1}{2}+iy}^{i\infty}[1-E_6(\tau)]\frac{ 16 y^4-(2\tau-1 )^4}{ y^3}\D\tau\label{eq:E22_a}
\end{align}is true for all    $ y>0$. Arguing similarly, we have\begin{align}
E_{2,2 }\left( \frac{n}{2}+iny \right)=(ny)^{2}-\frac{945 \zeta (5)}{4 \pi ^5 (ny)^3}-\frac{5in^{2}}{64}\int_{\frac{1}{2}+iy}^{i\infty}[1-E_6(n\tau)]\frac{ 16 y^4-(2\tau-1 )^4}{ y^3}\D\tau\label{eq:E22_b}
\end{align}for all $ y>0$ and $n\in\{2,3,6\}$. This eventually leads us to \eqref{eq:L_KZ}.\item We now   focus on $ \omega_*=\frac{1}{2}+\frac{i}{2\sqrt{3}}$, a point that is fixed by $ \widehat W_3$. Since $ 3\omega_*=3-\frac{1}{\omega_*}\in\varGamma_0(1)\omega_*$, we have $ E(3\omega_*,3)=E(\omega_*,3)$. Meanwhile, from $ 2\omega_*-1=-\frac{1}{6\omega_{*}-3}$ we can deduce $ E(2\omega_*,3)=E(6\omega_*,3)$, as well. Therefore, we may specialize    \eqref{eq:EZF_diff_repn}  to\begin{align}
0=\frac{651 \zeta (5)}{4 \pi ^5 }+i \int_{\omega_*}^{i\infty}\mathscr F_6(\tau)\left[\left(\tau-\frac{1}{2}\right)^{2}+\frac{1}{12}\right]^{2}\D\tau.
\end{align} With $ \mathscr F_6(\widehat W_3 \tau)=-27(2z-1)^{6}\mathscr F_6(\tau)$, we can turn the last displayed equation into\begin{align}
0=\frac{651 \zeta (5)}{4 \pi ^5 }+i \int_{\frac{1}{2}}^{i\infty}\mathscr F_6(\tau)\left(\tau-\frac{1}{2}\right)^{4}\D\tau+\frac{i}{6}\int_{\omega_*}^{i\infty}\mathscr F_6(\tau)\left(\tau-\frac{1}{2}\right)^{2}\D\tau.
\end{align} Thus, it remains to show that \begin{align}\begin{split}&
\int_{\omega_*}^{i\infty}\mathscr F_6(\tau)\left(\tau-\frac{1}{2}\right)^{2}\D\tau\\={}&\int_{\omega_*}^{i\infty}[E_6(\tau )-E_6(2\tau )]\left(\tau-\frac{1}{2}\right)^{2}\D\tau-\int_{3\omega_*}^{i\infty}[E_6(z )-E_6(2z)]\left(z-\frac{3}{2}\right)^{2}\D z\end{split}
\end{align} indeed vanishes. Setting $ z=\tau+1$ in the last integral, we see that \begin{align}
\int_{\omega_*}^{i\infty}\mathscr F_6(\tau)\left(\tau-\frac{1}{2}\right)^{2}\D\tau=\int_{\omega_*}^{3\omega_*-1}[E_6(\tau )-E_6(2\tau )]\left(\tau-\frac{1}{2}\right)^{2}\D\tau.
\end{align}Since $ M_6^{\varGamma_0(2)}(\tau)\colonequals E_6(\tau )-E_6(2\tau )$ transforms like $ M_6^{\varGamma_0(2)}(\widehat \gamma\tau)=(c\tau +d)^6M_6^{\varGamma_0(2)}(\tau),\forall \tau\in \mathfrak H,\widehat\gamma=\left(\begin{smallmatrix}a&b\\c&d\end{smallmatrix}\right)\in\varGamma_0(2)$, and $ 3\omega_*-1=\frac{\omega_*-1}{2\omega_*-1},\omega_*=\frac{(3\omega_*-1)-1}{2(3\omega_*-1)-1}$, we can confirm that\begin{align}\int
_{\omega_*}^{3\omega_*-1}[E_6(\tau )-E_6(2\tau )]\left(\tau-\frac{1}{2}\right)^{2}\D\tau=\int^{\omega_*}_{3\omega_*-1}[E_6(z )-E_6(2z )]\left(z-\frac{1}{2}\right)^{2}\D z
\end{align}for $ \tau=\frac{z-1}{2z-1}$, hence our conclusion.  \item Plugging  \eqref{eq:Fint_9765}  into  \eqref{eq:L_KZ}, we obtain\begin{align}
\begin{split}&3E_{2,2 }(6z)-E_{2,2 }(2z)-4[3E_{2,2 }(3z)-E_{2,2 }(z)]\\={}&5iy \int_{\frac{1}{2}+iy}^{i\infty}\mathscr F_6(\tau)\D\tau+\frac{5i}{16y^{3}} \int^{\frac{1}{2}+iy}_{\frac12}\mathscr F_6(\tau)(2\tau-1 )^4\D\tau.\end{split}
\end{align} Applying  $ \mathscr F_6(\widehat W_3 \tau)=-27(2z-1)^{6}\mathscr F_6(\tau)$ to the last integral, we arrive at \eqref{eq:EGZ_sum_symm}.

With   \eqref{eq:CCL''}, \eqref{eq:GZ_sum_spec} and \eqref{eq:EGZ_sum_symm}, we can confirm \eqref{eq:L4_Eichler}. \qedhere\end{enumerate} \end{proof}\begin{remark}The function $\mathscr F_6(z)$ defined in \eqref{eq:F_tau_defn} transforms like $ F_6(z)-F_6(2z)$ in Proposition \ref{prop:induced_Hecke6+3}. By symmetry considerations and asymptotic analyses, one can show that \begin{align}\begin{split}
\frac{\mathscr F_6(z)}{63}={}&-8[Z_{6,3}(z)]^3X_{6,3}(z)[1+4X_{6,3}(z)][1+16X_{6,3}(z)]\\{}&-144[Z_{6,3}(z)]^3[X_{6,3}(z)]^{2}[1+8X_{6,3}(z)],\end{split}
\end{align}in a similar fashion as \eqref{eq:Z63X63'_E4_form}.
\eor\end{remark}
 \section{Discussions\label{sec:disscussions}}\subsection{The 8-Bessel problem} The numerical investigations of Broadhurst and Mellit did  not stop at the 5-loop vacuum. For the Bessel moments $ \big\langle I_{0}^{a}K_{0}^{8-a},t\big\rangle$, Broadhurst  considered the symmetric power $ \Sym^8\Kl_2$ of Kloosterman sums \cite[\S7.6]{Broadhurst2016}, whose native cusp form \begin{align}f_{6,6}(z)\colonequals
\frac{ [\eta (2 z) \eta (3 z)]^{9}}{[\eta (z)\eta (6 z)]^{3}}+\frac{ [\eta ( z) \eta (6 z)]^{9}}{[\eta (2z)\eta (3 z)]^{3}}
\end{align}has weight 6 and level 6, as shown by Yun and Vincent \cite{Yun2015}. Several formulae relating the critical values of $ L(f_{6,6},s)$ and non-vacuum diagrams $ \big\langle I_{0}^{a}K_{0}^{8-a},t\big\rangle$ ($ a\in\{1,2,3,4\}$) have been conjectured by Broadhurst \cite[\S7.6]{Broadhurst2016} and proved by the present author (see \cite[\S5]{Zhou2017WEF} and \cite[\S3]{Zhou2019BMdimQ}). Broadhurst--Mellit discovered numerically that  (see \cite[\S7.2]{BroadhurstMellit2016} or  \cite[Conjecture 6]{Broadhurst2016})\begin{align}
\hat{\mathsf M}_6\colonequals{}&\det\begin{pmatrix*}[r]\big\langle K_0^8,t\big\rangle & \big\langle K_0^8,t^{3}\big(1-2t^2\big)\big\rangle \\[3pt]
\big\langle I_{0}^{2}K_0^6,t\big\rangle & \big\langle I_{0}^{2}K_0^6,t^{3}\big(1-2t^2\big)\big\rangle \\
\end{pmatrix*}=\frac{6075}{128\pi^{2}}L(f_{6,6},7),\label{eq:BMdet66}
\end{align}but remained reticent about its potential connections to any Mahler measures \cite[\S7.4]{Broadhurst2016}.

We note that $\hat{\mathsf M}_6 $ [defined in \eqref{eq:BMdet66}] is not the same as the $ 3\times3$ determinant $  \check{\mathsf M}_6$. The next proposition quantifies this discrepancy.
\begin{proposition}[Relation between $\check{\mathsf M}_6$ and $\hat{\mathsf M}_6 $]\label{lm:M6M6}The following identity holds:\begin{align}\check{\mathsf M}_6\colonequals{}&
\det \begin{pmatrix*}[r]F_{6,0}^1(1) & F_{6,0}^2(1) & F_{6,0}^3(1) \\
F_{6,2}^1(1) & F_{6,2}^2(1) & F_{6,2}^3(1) \\
F_{6,3}^1(1) & F_{6,3}^2(1) & F_{6,3}^3(1) \\
\end{pmatrix*}=\frac{5 \pi ^4 }{2^{15}\cdot 3^3}\big\langle K_0^8,t\big(1-2^{3}\cdot 3^{2}t^{2}\big)\big\rangle+\frac{5 \pi ^2\hat{\mathsf M}_6}{2^6 \cdot3^3}.\label{eq:7loop_red}
\end{align}\end{proposition}\begin{proof}All we need is  some  known identities involving entries of $ \check{\mathsf M}_6$, namely \cite[(98)]{Zhou2018ExpoDESY}\begin{align}
\left\{\begin{array}{@{}r@{\,=\,}l} F_{6,3}^1(1)&\frac{1}{\pi^2}F_{6,1}^1(1),\\F_{6,3}^2(1)&\frac{1}{\pi^2}F_{6,1}^2(1)+\frac{\pi^2}{2^7},\\F_{6,3}^3(1)&\frac{1}{\pi^2}F_{6,1}^3(1)+\frac{\pi^2}{2^8},\\\frac{5\pi^6}{2^{11}\cdot3}&\det\left(\begin{smallmatrix}F_{6,1}^1(1) & F_{6,1}^2(1)-2F_{6,1}^3(1) \\
F_{6,2}^1(1) & F_{6,2}^2(1)-2F_{6,2}^3(1) \\
\end{smallmatrix}\right),\end{array}\right.
\end{align}and \cite[Theorem 1.4]{Zhou2019BMdimQ} \begin{align}
\left\{ \begin{array}{@{}r@{\,=\,}l}F_{6,1}^1(1)&2^{3}\cdot 3^{2}F_{6,1}^2(1)+\frac{7\pi^{4}}{2^{4}\cdot3},\\F_{6,2}^1(1)&2^{3}\cdot 3^{2}F_{6,2}^2(1),\\F_{6,3}^1(1)&2^{3}\cdot 3^{2}F_{6,3}^2(1)-\frac{5\pi^{2}}{2^{2}\cdot3}.\end{array}\right.
\end{align}The rest is just elementary manipulations of  determinants. \end{proof}

Matuzas \cite{Matuzas77zeta5} has recently proved the  Desbois--Ouvry vacuum sum rule $ \big\langle K_0^8,t\big(1-2^{3}\cdot 3^{2}t^{2}\big)\big\rangle=77\zeta(5)$ \cite[(69)]{DesboisOuvry2012}, where $ \zeta(5)\colonequals \sum_{n=1}^\infty\frac1{n^5}$. Therefore, we may reformulate \eqref{eq:BMdet66} into\begin{align}
\mathsf{m}_6\colonequals m\left( 1+\sum^7_{j=1}x_j \right)=\frac{154}{9 \pi ^4} \zeta (5)+\frac{5400 }{\pi ^8}L(f_{6,6},7).\label{eq:Mahler_f66}
\end{align}The last identity has been verified by Brunault--Wang \cite{BrunaultWang2026m4m7}, which also allows us to confirm \eqref{eq:BMdet66}. \subsection{Asymptotic behavior of Mahler measures and vacuum determinants}Using Broadhurst's identity 
(see \cite[last formula on p.~978 and penultimate formula on p.~981]{BSWZ2012},  \cite[(9)]{Broadhurst2009} as well as  \cite[(122)]{Broadhurst2016})
\begin{align}
m\left( \sum_{j=0}^n x_j \right)=\log M\left( \sum_{j=0}^n x_j \right)=-\gamma_{0}+\log 2-(n+1)\int_0^\infty J_{1}(x)[J_0(x)]^{n}\log x\D x,\tag{\ref{eq:BroadhurstMahler}$'$}
\end{align} one may correct Smyth's result \cite[(23)]{Smyth1981}
as\begin{align}
\lim_{n\to \infty}\frac{M\left( \sum_{j=0}^n x_j \right)}{\sqrt{n}}=\lim_{n\to \infty}\frac{\exp\left( -\gamma_{0}+\log 2-\frac{n+1}{2}\int_0^\infty xe^{-\frac{nx^{2}}{4}}\log x\D x \right)}{\sqrt{n}}=e^{-\frac{\gamma_0}{2}}.\label{eq:MSlim}
\end{align}
The first correction to \cite[(23)]{Smyth1981}
 was given by Myerson--Smyth \cite{MyersonSmyth1982}. Broadhurst's identity with steepest descent  recovers both the leading-order and subleading-order asymptotic behavior of $M\left( \sum_{j=0}^n x_j \right)$ as $ e^{-\frac{\gamma_0}{2}}\sqrt{n}+O\left( \frac{\log  n}{\sqrt{n}} \right)$.

Doubtlessly, a key identity \eqref{eq:VacDetMahler}  allows us to evaluate the asymptotic behavior of the vacuum determinant $ \check{\mathsf M}_n$ from \eqref{eq:MSlim}, which is otherwise hardly deducible from individual matrix entries.
\subsection{Bloch--Kerr--Vanhove sunrise on $ \varGamma_0(6)_{+3}$ and Samart's identities\label{subsubsec:BKVsunrise}}

The arithmetic analysis in \S\ref{sec:arithV5}  brings us  a functional relation for the Bloch--Kerr--Vanhove sunrise integral \cite[\S2.3]{BlochKerrVanhove2015}, which generalizes   Samart's identities \cite[(3)]{Samart2016}. \begin{proposition}[Bloch--Kerr--Vanhove]If we define the $3$-loop sunrise with   off-shell parameter $ u\in\mathbb C\smallsetminus(16,\infty)$ by the Schwinger integral  \cite[\S8, (8.5) and (8.11)]{Vanhove2014Survey}\begin{align}
F_{3,\SunRise}(u)=\frac{1}{2^{3}}\int_{(0,\infty)^{3}}\frac{1}{(1+X+Y+Z)\left( 1+\frac{1}{X} +\frac{1}{Y}+\frac{1}{Z}\right)-u}\frac{\D X}{X}\frac{\D Y}{Y}\frac{\D Z}{Z},
\end{align}then we have a modular parametrization\begin{align}\mathscr 8F_{3,\SunRise}(-64X_{6,3}(z))=Z_{6,3}(z)\left[\frac{7\zeta(3)}{8}+\frac{ \pi ^3 i}{20}\int_z^{i\infty}\mathscr F_4(\tau)(z-\tau)^2\D\tau\right]\label{eq:3loopSRmod}
\end{align} that applies to  any  $ z\in\mathbb{Z}+\mathfrak H\cap(\mathfrak D_{6,3}\cup\partial\mathfrak D_{6,3})$ (\textit{i.e.}~a point in a horizontal translate of the fundamental domain shown in Fig.~\ref{fig:fun_dom}\textit{c}), provided that $ u=-64X_{6,3}(z)\notin(16,\infty)$. \end{proposition}\begin{proof}One can  derive \eqref{eq:3loopSRmod}  by applying a Fricke involution   $ \widehat W_6z=-\frac{1}{6z}$ to a formula of Bloch--Kerr--Vanhove \cite[(2.3.20)]{BlochKerrVanhove2015}.\end{proof}\begin{corollary}[Sum rules for off-shell $3$-loop sunrise] The Eichler integral for off-shell $3$-loop sunrise (cf.\ \cite[(3.3.1)]{Zhou2017WEF})\begin{align}
\mathscr E_{3,\SunRise}(z)\colonequals\frac{7\zeta(3)}{8}+\frac{ \pi ^3 i}{20}\int_z^{i\infty}\mathscr F_4(\tau)(z-\tau)^2\D\tau\label{eq:SR3Eichler}
\end{align}agrees with $ F_{3,\SunRise}(-64X_{6,3}(z))/Z_{6,3}(z)$ when  $z\in\mathbb{Z}+\mathfrak H\cap(\mathfrak D_{6,3}\cup\partial\mathfrak D_{6,3})$, and satisfies a sum rule  \begin{align}
2\mathscr E_{3,\SunRise}(z)={}&\mathscr E_{3,\SunRise}\left(\frac{z}{2}\right)+\mathscr E_{3,\SunRise}\left(\frac{z+1}{2}\right)
\label{eq:3loopSRsum}\end{align} for all $ z\in\mathfrak H$. Furthermore, if we set\begin{align}
u_{\pm}=\frac{(12-u) u\pm(4-u) \sqrt{(u-16) u}}{2},\quad r(u)={\sqrt[3]{-\frac{u_{+}}{u_{-}}}},\label{eq:u+-_ru}
\end{align} with the understanding that $ e^{-\pi i/3}\sqrt[3]{-x}=\sqrt[3]{x}>0$ for $ x>0$, then we can rewrite \eqref{eq:3loopSRsum}  as \begin{align}
2F_{3,\SunRise}(u)=\frac{F_{3,\SunRise}(u_{-})}{r(u)}+r(u)F_{3,\SunRise}(u_{+})\label{eq:3loopSRsum'}\tag{\ref{eq:3loopSRsum}$'$}
\end{align} for $ u\in(-\infty,0)\cup(0,4]$.\end{corollary}\begin{proof}
 The sum rule   \eqref{eq:3loopSRsum}  is a direct consequence of  \eqref{eq:F4sum} and  \eqref{eq:3loopSRmod}.

  We may turn  \eqref{eq:3loopSRsum}  into  \eqref{eq:3loopSRsum'},  upon solving $ X_{6,3}\left(\frac{z}{2}\right)$ and  $ X_{6,3}\big(\frac{z+1}{2}\big)$  from  a quadratic equation whose coefficients reside in $ \mathbb Z[u]$ [cf.\  \eqref{eq:X63_sum_mod} and \eqref{eq:X63_prod_mod}], while noting that   $\left[\frac{Z_{6,3}( \frac{z}{2} )}{Z_{6,3}(z)}\right]^3=\frac{X_{6,3}(z)}{\left[X_{6,3}(\frac{z}{2})\right]^2}=-\frac{X_{6,3}(\frac{z+1}{2})}{X_{6,3}(\frac{z}{2})}$ [cf.~\eqref{eq:X63_prod_mod}]     and  $ r(u)=\frac{Z_{6,3}( \frac{z}{2} )}{Z_{6,3}(z)}=\frac{Z_{6,3}(z)}{Z_{6,3}( \frac{z+1}{2} )}$ [cf.~\eqref{eq:Z63_prod_mod}].\end{proof}\begin{remark} For $ u=-2$ and $ u=4$, the sum rule \eqref{eq:3loopSRsum'} incorporates   Samart's identities \cite[(3)]{Samart2016} \begin{align} F_{3,\SunRise}(16)=2F_{3,\SunRise}(4)=8[F_{3,\SunRise}(-2)- F_{3,\SunRise}(-32)]\label{eq:SamartSRsum}\end{align}  as special cases.\eor\end{remark}

\subsection{Some notes on $ L(f_{3,12},3)$,  $ L(f_{3,15},3)$, and $ L(f_{3,16},3)$}We can (partially) extend the service in \S\S\ref{subsubsec:latticeCCL}--\ref{subsubsec:latticeEichler} to $ L(f_{3,12},3)$, $ L(f_{3,15},3)$, and $ L(f_{3,16},3)$, three special $L$-values defined on the verge of the critical strip $ 0<\R s<3$.

In \eqref{eq:eta3eta5}--\eqref{eq:eta1eta15}, we have recapitulated
the  lattice sum formulation of $ f_{3,15}(z)\colonequals[\eta(3z)\eta(5z)]^3+[\eta(z)\eta(15z)]^3\in\mathscr S_3(\varGamma_0(15),\chi_{-15})=\mathbb C [\eta(3z)\eta(5z)]^3\oplus\mathbb C[\eta(z)\eta(15z)]^3$ by  Chan--Cooper--Liaw \cite[(4.2) and (4.4)]{ChanCooperLiaw2008}.
In the  work quoted \cite[(4.1) and (4.3)]{ChanCooperLiaw2008}, one can also find analogous formulae for $ f_{3,12}(z)\colonequals[\eta(2z)\eta(6z)]^{3} \in\mathscr S_3(\varGamma_0(12),\chi_{-6})=\mathbb{C}[\eta(2z)\eta(6z)]^{3} $ and $ f_{3,16}(z)\colonequals[\eta(4z)]^{6}\in\mathscr S_3(\varGamma_0(16),\chi_{-4})=\mathbb{C}[\eta(4z)]^{6}$:
\begin{align}
[\eta(2\tau)\eta(6\tau)]^3={}&\frac{1}{2}\sum_{m,n\in\mathbb Z}\big(m+in \sqrt{3}\big)^2e^{2\pi i(m^{2}+3n^{2})\tau},\\{[}\eta(4\tau)]^6={}&\frac{1}{2}\sum_{m,n\in\mathbb Z}\big(m+in \sqrt{4}\big)^2e^{2\pi i(m^{2}+4n^{2})\tau}.
\end{align} With these lattice sums, we may modify the proofs for \eqref{eq:CCL} and \eqref{eq:CCL''} into quick verifications of the following identities:\begin{align}L(f_{3,12},3)={}&\frac{\pi^{4}}{90\sqrt{3}}E_{2,1}\big(i\sqrt{3}\big)=\frac{\pi^{4}}{90\sqrt{3}}E_{2,1}(6\omega_*),\\
L(f_{3,15},3)={}&\frac{\pi^{4}}{135\sqrt{15}}[3E_{2,1}(3\tau_*)-E_{2,1}(\tau_*)],\\L(f_{3,16},3)={}&\frac{\pi^{4}}{180}E_{2,1}(2i).
\end{align}Here, as before, we have  $ \tau_*\colonequals\frac{1}{2} +\frac{i\sqrt{5}}{2\sqrt{3}}$, $ \omega_*\colonequals\frac12+\frac{i}{2\sqrt{3}}$, and\begin{align}
E_{2,1}(z)\colonequals \frac{1}{2}\sum_{\substack{m,n\in\mathbb Z\\\gcd(m,n)=1}}\frac{\I z}{|m+nz|^{2}(m+nz)^2}=\frac{45}{\pi^{4}}\sum_{\substack{m,n\in\mathbb Z\\m^2+n^{2}\neq0}}\frac{\I z}{|m+nz|^{2}(m+nz)^2},
\end{align} is a non-holomorphic Eisenstein series introduced by Gross--Zagier \cite[p.~296]{GrossZagierI}.

\begin{proposition}[Eichler integrals for $ L(f_{3,12},3)$ and $ L(f_{3,16},3)$]The following formulae hold true: {\allowdisplaybreaks\begin{align}\begin{split}&
\frac{540\sqrt{3}}{\pi^{4}}L(f_{3,12},3)=3E_{2,1}(6\omega_{*})-E_{2,1}(2\omega_{*})-2[3E_{2,1}(3\omega_{*})-E_{2,1}(\omega_{*})]\\={}&-\frac{105 \zeta (3)}{4 \pi ^3 (\I\omega_*)^2}+\frac{3i}{8}\int_{\omega_*}^{i\infty}\mathscr F_4(\tau)\frac{4( \I\omega_*)^2-(2\tau-1)^{2}}{( \I\omega_*)^2}\D\tau,\end{split}\label{eq:Lf312_int}\\\begin{split}&\frac{180}{\pi^{4}}L(f_{3,16},3)=E_{2,1}(2i)-2E_{2,1}(i)
\\={}&\frac{315 \zeta (3)}{8 \pi ^3 }-360i\int_{i}^{i\infty}\frac{[\eta(2\tau)]^{16}}{[\eta(\tau)]^{8}}(1-\tau^{2})\D\tau,\end{split}\label{eq:Lf316_int}\end{align}}where $\mathscr F_4(\tau)=E_4(\tau)-E_{4}(2\tau)-9E_4(3\tau)+9E_{4}(6\tau)$ and $240\frac{[\eta(2\tau)]^{16}}{[\eta(\tau)]^{8}}=E_4(\tau )-E_4(2\tau) $.\end{proposition}\begin{proof}In view of \eqref{eq:E22_via_EZF}, along with the facts that both $ i$ and $ \varrho=\frac{1+i\sqrt{3}}{2}$ are elliptic points fixed by non-trivial transformations in $ \varGamma_0(1)$, we immediately arrive at  $ E_{2,1}(i)=0$ and $ E_{2,1}(\varrho)=E_{2,1}(3\omega_{*}=\varrho+1)=0$. Further exploiting the $\varGamma_0(1) $-invariance of $ E(z,2       )$, we then obtain $ E_{2,1}(i\sqrt{3})=-\frac{1}{3}E_{2,1}(i/\sqrt{3})=-\frac{1}{3}E_{2,1}(2\omega_{*})$, as well as $ E_{2,1}(\omega_{*}=-1/(\varrho-2))=0$.

Thus far, we  can confirm the first equality in either \eqref{eq:Lf312_int} or \eqref{eq:Lf316_int}.

For $ z=\frac{1}{2}+iy,y>0$, one can use the techniques in Proposition \ref{prop:Eichler_f315} to show that \begin{align}\begin{split}&
3E_{2,1}(6z)-E_{2,1}(2z)-2[3E_{2,1}(3z)-E_{2,1}(z)]\\={}&-\frac{105 \zeta (3)}{4 \pi ^3 y^2}+\frac{3i}{8}\int_{z}^{i\infty}\mathscr F_4(\tau)\frac{4y^2-(2\tau-1)^{2}}{y^{2}}\D\tau,
\end{split}\label{eq:E21Eichler}\end{align}which embodies  the second equality in  \eqref{eq:Lf312_int} as a special case. Meanwhile, for   $ z/i=y>0$, a similar argument leads us to\begin{align}
E_{2,1}(2z)-2E_{2,1}(z)=\frac{315 \zeta (3)}{8 \pi ^3 y^2}+\frac{3i}{2}\int_{z}^{i\infty}[E_4(2\tau )-E_4(\tau)]\frac{y^2-\tau^{2}}{y^{2}}\D\tau,
\end{align} which proves  \eqref{eq:Lf316_int} in its entirety.
  \end{proof}\begin{remark}The $s=1$ case of \eqref{eq:GZ_sum_spec} brings us $ 3E_{2,1}(6\tau_{*})-E_{2,1}(2\tau_{*})=2[3E_{2,1}(3\tau_{*})-E_{2,1}(\tau_{*})]$. Thus, when $z=\tau_*$, one gets \begin{align}
0=-\frac{105 \zeta (3)}{4 \pi ^3 (\I\tau_*)^2}+\frac{3i}{8}\int_{\tau_*}^{i\infty}\mathscr F_4(\tau)\frac{4( \I\tau_*)^2-(2\tau-1)^{2}}{( \I\tau_*)^2}\D\tau
\end{align}from \eqref{eq:E21Eichler}, instead of an Eichler integral representation of $ L(f_{3,15},3)$ in the spirit of Proposition \ref{prop:Eichler_f315}.  \eor\end{remark}\begin{remark}Our construction of  \eqref{eq:L4_Eichler} was originally motivated by an attempt to gain some quick insight into a formula derived by Bertin \cite[\S4.3]{Bertin2008} and reformulated by Samart \cite[\S6]{Samart2016}:\begin{align}
m\left( (1+x_1+x_2+x_3)\left( 1+\frac{1}{x_1}+\frac{1}{x_2}+\frac{1}{x_3} \right)-4 \right)=\frac{12\sqrt{3}}{\pi^3}L(f_{3,12},3),\label{eq:BertinSamart}
\end{align}where $ f_{3,12}(\tau):=[\eta(2\tau)\eta(6\tau)]^3$ is a cusp form of weight 3 and level 12, representable by a lattice sum $ f_{3,12}(\tau)=\frac{1}{2}\sum_{m,n\in\mathbb Z}(m+in \sqrt{3})^2e^{2\pi i(m^{2}+3n^{2})\tau}$ of Chan--Cooper--Liaw \cite[(4.1)]{ChanCooperLiaw2008}. Integrating the last lattice sum, we found $ L(f_{3,12},3)=\frac{\zeta(4)}{\sqrt{3}}E_{2,1}(i\sqrt{3})=\frac{\zeta(4)}{\sqrt{3}}E_{2,1}(6\omega_{*})$. Exploiting the $\varGamma_0(1) $-invariance of $ E(z,2       )$, we then obtained $ E_{2,1}(i\sqrt{3})=-\frac{1}{3}E_{2,1}(i/\sqrt{3})=-\frac{1}{3}E_{2,1}(2\omega_{*})$, as well as $ E_{2,1}(3\omega_*)=E_{2,1}(\omega_{*})=0$. Therefore, we arrived at an Eichler integral representation \begin{align}\begin{split}&
\frac{6\sqrt{3}}{\zeta(4)}L(f_{3,12},3)=3E_{2,1}(6\omega_{*})-E_{2,1}(2\omega_{*})-2[3E_{2,1}(3\omega_{*})-E_{2,1}(\omega_{*})]\\={}&-\frac{105 \zeta (3)}{4 \pi ^3 (\I\omega_*)^2}+\frac{3i}{8}\int_{\omega_*}^{i\infty}\mathscr F_4(\tau)\frac{4( \I\omega_*)^2-(2\tau-1)^{2}}{( \I\omega_*)^2}\D\tau,\end{split}
\end{align}where $ \mathscr F_4(\tau)=E_4(\tau)-E_{4}(2\tau)-9E_4(3\tau)+9E_{4}(6\tau)=\frac{120}{\pi i}Z_{6,3}(\tau)\frac{\D X_{6,3}(\tau)}{\D \tau}$. With modular transformations, we turned the last integral representation into\begin{align}
\frac{6\sqrt{3}}{\zeta(4)}L(f_{3,12},3)=3i\int_{\omega_*}^{i\infty}\mathscr F_4(\tau)\D\tau=-\frac{630 \zeta (3)}{\pi ^3}-9i\int_{\omega_*}^{i\infty}\mathscr F_4(\tau)(2\tau-1)^{2}\D\tau,
\end{align} before building\begin{align}\begin{split}&
m\left( (1+x_1+x_2+x_3)\left( 1+\frac{1}{x_1}+\frac{1}{x_2}+\frac{1}{x_3} \right)+64X_{6,3}(z) \right)\\={}&\frac{7\zeta(3)}{\pi^2}+\frac{2  \pi }{5}\R\int_{z}^{i\infty}\mathscr F_4(\tau)i\tau^{2}\D\tau\end{split}
\end{align} on another result of Bertin \cite[Th\'eor\`eme 1.1(2)]{Bertin2008} paraphrased by Samart \cite[\S6]{Samart2016}. This allowed us to recover  \eqref{eq:BertinSamart} after a little algebra. \eor\end{remark}

\end{document}